\documentclass[final,hidelinks,onefignum,onetabnum]{siamart251216}

\usepackage[utf8]{inputenc}
\usepackage[T1]{fontenc}
\usepackage[english]{babel}
\usepackage{amsfonts,amssymb}
\usepackage{graphicx}
\usepackage{multirow}
\usepackage{float}
\usepackage{tikz}
\usetikzlibrary{arrows.meta}

\newsiamremark{remark}{Remark}
\newsiamremark{example}{Example}

\newcommand{\TITLE}{Directional Rank Conditions and Multiplier-Independent Second-Order Optimality in Nonlinear Programming}
\newcommand{\FINANCIAMENTO}{This work has been partially supported by
    CEPID-CeMEAI (FAPESP 2013/07375-0),
    FAPESP (grants 2018/24293-0, 2017/18308-2, 2024/22723-9, 2024/12967-8 and 2026/08792-3),
    CNPq (grants 306988/2021-6, 407147/2023-3 and 302520/2025-2),
    PRONEX--CNPq/FAPERJ (grant E-26/010.001247/2016) and
    UNICAMP/PRP/FAEPEX (grant 3319/23).}

\newcommand{\R}{\mathbb{R}}
\newcommand{\Rn}{\mathbb{R}^{n}}
\newcommand{\xs}{x^{*}}
\newcommand{\linear}{\mathcal{L}_{\Omega}(x^{*})}
\newcommand{\tangent}{\mathcal{T}_{\Omega}(x^{*})}

\headers{Directional Rank and Second-Order Optimality}%
{R. Andreani, G. Haeser, M. da Rosa, and T. P. Silveira}

\title{\TITLE\thanks{\funding{\FINANCIAMENTO}}}

\author{%
R. Andreani\thanks{Department of Applied Mathematics,
Universidade Estadual de Campinas, Campinas, SP, Brazil
(\email{andreani@unicamp.br}, \email{mdarosa@unicamp.br}).}
\and
G. Haeser\thanks{Department of Applied Mathematics,
Institute of Mathematics and Statistics, University of S\~ao Paulo,
S\~ao Paulo, SP, Brazil (\email{ghaeser@ime.usp.br}).}
\and
M. da Rosa\footnotemark[2]
\and
T. P. Silveira\thanks{Department of Mathematics,
Aeronautics Institute of Technology, S\~ao Jos\'e dos Campos, SP,
Brazil (\email{thiago.silveira@gp.ita.br}).}
}

\begin{document}
\maketitle

\begin{abstract}
Second-order necessary optimality conditions describe the curvature of the Lagrangian along critical directions, but neither their strong nor their weak form is guaranteed under the Mangasarian--Fromovitz constraint qualification. We prove that, under the constrained constant rank of the subspace component condition, any locally equivalent reduction satisfying the Mangasarian--Fromovitz condition preserves the critical cone, the critical subspace, and, through suitable multiplier correspondences, the Lagrangian quadratic forms on the linearized cone. Consequently, the strong second-order necessary condition transfers in both directions, for some and for every multiplier. Combined with a rank-plus-one assumption, this yields the weak second-order necessary condition for some multiplier at local minimizers, extending the known result under the Mangasarian--Fromovitz condition. Under the same constrained condition, we prove that the strong second-order necessary condition holds for every  multiplier at a local minimizer whenever at most one active inequality outside the subspace component is tangent to each nonzero critical direction; this bound is sharp. We introduce a strong variant of the constrained condition, strictly weaker than the strong constant rank of the subspace component condition. It implies the Reformulated-McCormick condition, yielding the strong second-order necessary condition for every multiplier at local minimizers and multiplier invariance of the Lagrangian quadratic form along critical directions at any Karush--Kuhn--Tucker point. Finally, every feasible accumulation point of a second-order safeguarded augmented Lagrangian method at which the new condition holds satisfies the Karush--Kuhn--Tucker conditions and the weak second-order necessary condition for every Lagrange multiplier.
\end{abstract}


\section{Introduction}\label{sec:introduction}
We study second-order necessary optimality conditions for the nonlinear programming problem \eqref{NLP} under weak constraint qualifications. Convergence to a Karush--Kuhn--Tucker (KKT) point alone does not ensure a second-order necessary condition. Moreover, when multipliers are nonunique, their Lagrangian quadratic forms may differ along critical directions.

Without a constraint qualification, second-order necessary conditions can be formulated using Fritz--John  multipliers,  which include a multiplier associated with the objective function and may depend on the direction considered in the critical cone \cite{Bonnans2000}. Under the Mangasarian--Fromovitz constraint qualification (MFCQ) \cite{Mangasarian1967}, these multipliers can be normalized to yield Lagrange multipliers, but the directional dependence may remain. Nevertheless, we do not pursue this approach in the present paper because, to the best of our knowledge, it is not closely aligned with current algorithmic practice. See the discussion in the extended version of \cite{Behling2018}.

From an algorithmic perspective, second-order conditions involving a single multiplier are particularly relevant. Practical second-order methods often assess the Lagrangian Hessian on the critical subspace, consisting of directions orthogonal to all active constraint gradients. Requiring positive semidefiniteness on this subspace for some KKT multiplier yields the weak second-order necessary condition \cite{Andreani2010b}.

This motivates examining which constraint qualifications ensure second-order necessary conditions involving a single multiplier. At a local minimizer satisfying the linear independence constraint qualification (LICQ),  the Lagrange multiplier is unique and the strong second-order necessary condition (SSOC) holds. Under MFCQ, however, neither SSOC nor even its weak counterpart (WSOC) is guaranteed \cite{Arutyunov1991,Anitescu2000}. Thus, the positive linear independence underlying MFCQ, in contrast to the linear independence required by LICQ, is not sufficient to ensure these second-order properties.

In this context, constraint qualifications based on the control of the rank of families of constraint gradients have proved particularly suitable for second-order analysis.  Among them, the constant-rank constraint qualification (CRCQ), introduced by Janin \cite{Janin1984a}, guarantees SSOC for every Lagrange multiplier at local minimizers \cite[Theorem~3.1]{Andreani2010b}. Its relaxed version (RCRCQ) \cite{Minchenko2011b} provides the same guarantee while requiring constant rank only for families containing all equality constraint gradients and an arbitrary subset of active inequality constraint gradients. A more refined analysis, based on the subspace component $J_-(\xs)$, led to the constant rank of the subspace component (CRSC) \cite{Andreani2012a} and, more recently, to its constrained version (C-CRSC) \cite{andreani2025c}, which, to the best of our knowledge, is the weakest known constraint qualification guaranteeing a locally equivalent reformulation that satisfies MFCQ. However, since both conditions are weaker than MFCQ, they cannot, by themselves, guarantee second-order conditions depending on a single Lagrange multiplier, and additional assumptions are therefore required.

Strong CRSC \cite{andreani2026minimal}, which is strictly weaker than RCRCQ, provides additional rank control and implies Ref.--McCormick \cite{Silveira2023}. This curve-based condition \cite{fazzio2022note} guarantees SSOC for every multiplier at local minimizers. These results motivate studying second-order transfer under C-CRSC and identifying weaker rank assumptions that retain the Ref.--McCormick curve structure.

A related question concerns second-order conditions at algorithmic accumulation points, which need not be local minimizers. In \cite{Andreani2025ALAKKT2}, AL-AKKT2 characterizes the feasible accumulation points of a second-order safeguarded augmented Lagrangian method, and Strong CRSC ensures WSOC at these points. This raises the question of whether the weaker Strong C-CRSC condition retains this algorithmic guarantee.

Our main contributions are:
\begin{enumerate}
    \item \emph{Second-order transfer through MFCQ reductions.} Under C-CRSC, we prove that the reduction preserves the Lagrangian quadratic forms on the linearized cone. Consequently, SSOC transfers in both directions, both for some multiplier and for every multiplier. Combined with the rank-plus-one result     \cite{Andreani2007b,mascarenhas2019simple}, this yields WSOC for some multiplier at local minimizers. An example shows that MFCQ-reducibility alone does not suffice for the transfer.

    \item \emph{A  directional condition for SSOC.} Under C-CRSC, we prove that SSOC holds for every multiplier at a local minimizer if at most one active inequality outside $J_-(\xs)$ is tangent to each nonzero critical direction.

    \item \emph{The Strong C-CRSC condition.} We introduce a constraint qualification that extends the rank control of C-CRSC to additional directionally active inequalities. We prove that Strong C-CRSC is strictly weaker than Strong CRSC and implies Ref.--McCormick, hence SSOC for every multiplier at local minimizers. We also establish its position in the hierarchy of constraint qualifications.

    \item \emph{Multiplier invariance.} Although SSOC may hold for some multipliers and fail for others \cite{Baccari2004}, we prove that, under Ref.--McCormick, the Lagrangian quadratic form along each critical direction is independent of the multiplier at any KKT point. This property also holds under Strong C-CRSC.

    \item \emph{Second-order augmented Lagrangian convergence.} We prove that Strong C-CRSC implies AL2-regularity. Under this condition, AL-AKKT2 is equivalent to WSOC for some, and hence every, Lagrange multiplier. This extends the convergence guarantee under Strong CRSC to a strictly weaker condition. Examples show that Strong C-CRSC and strong-EB are independent, although Strong C-CRSC implies strong-EB whenever the critical subspace is nonzero.
\end{enumerate}

The paper is organized as follows.  Section~\ref{sec:preliminaries} recalls the background and auxiliary results. Section~\ref{sec:reduction_cq_and_wsoc} studies second-order transfer through MFCQ reductions, and Section~\ref{sec:directional_rank_gap_ssoc} examines directional conditions for SSOC. Section~\ref{sec:multiplier_invariance} establishes multiplier invariance. Section~\ref{sec:strong_c_crsc} introduces Strong C-CRSC and derives its geometric and algorithmic consequences. Section~\ref{sec:conclusions} concludes the paper.

\section{Preliminaries and background}
\label{sec:preliminaries}

In this section, we recall the basic geometric concepts and constraint qualifications used throughout the paper. We  also collect auxiliary results used in the proofs.

Let us consider the nonlinear programming problem
\begin{align}\label{NLP}
 \min\quad   &f(x)  \nonumber\\
\text{s.t.}\quad & h(x) = 0,\quad g(x)\leq 0, \tag{NLP}
\end{align}
where $f:\R^n\to \R$, $h:\R^n\to \R^m$, and $g:\R^n\to \R^p$ are twice continuously differentiable. We denote the feasible set of \eqref{NLP} as $\Omega := \{x\in \R^n \mid h_i(x)=0, \ g_j(x)\leq 0, \ i=1,\ldots,m,\ j=1,\ldots, p\}$. Given a feasible point $\xs$, we define $\mathcal{A}(\xs)$ as the subset of indexes $j \in \{1,\ldots,p\}$ such that $g_{j}(\xs) = 0$. The tangent cone to $\Omega$ at $\xs$ is defined as follows
$$\tangent := \{d\in \R^n\mid \exists \{t_k\}\downarrow 0,\ \{d^k\}\to d \ \text{ such that } \ \xs+t_kd^k \in \Omega \ \forall k \}$$
and the linearized cone at $\xs$ by
$$ \linear := \left\{ \begin{tabular}{c|cl}
\multirow{2}{*}{$d \in \mathbb{R}^{n}$} & $\nabla h_{i}(\xs)^{\top}d = 0,$    & $i = 1,2,\ldots, m$ \\
                                        & $\nabla g_{j}(\xs)^{\top}d \leq 0,$ & $j \in \mathcal {A}(\xs)$ \\
\end{tabular}  \right\}.$$
It is known that $\tangent \subseteq \linear$ but the other inclusion is not always valid. Given a cone $K \subset \Rn$, we define its polar cone as $K^{\circ} := \{v \in \Rn \mid v^\top d \leq 0, \ \forall d  \in K\}$.

At a local minimizer $\xs$, we have $-\nabla f(\xs)\in\tangent^\circ$. The stronger condition $-\nabla f(\xs)\in\linear^\circ$ admits a multiplier representation, since
$$\linear^{\circ} = \left\{v \in \R^{n} \ \left| \ v = \displaystyle \sum_{i=1}^{m} \lambda_{i}\nabla h_{i}(\xs) + \sum_{j \in \mathcal {A}(\xs)} \mu_{j} \nabla g_{j}(\xs), \ \mu_{j} \geq 0 \right.  \right\}.$$
Thus, $-\nabla f(\xs)\in\linear^\circ$ is equivalent to the existence of multipliers $\lambda\in\R^m$ and $\mu\in\R_+^p$ satisfying the Karush-Kuhn-Tucker (KKT) conditions:
\begin{equation}\label{kkt}
\nabla_x L(\xs,\lambda,\mu) = 0, \qquad g_{j}(\xs)\mu_{j} = 0,\quad  j=1,\ldots,p,
\end{equation}
where $ L(x,\lambda,\mu):= f(x)+\sum_{i=1}^m\lambda_i h_i(x) +\sum_{j=1}^p\mu_j g_j(x)$ is the Lagrangian function.

Guignard's constraint qualification \cite{Guignard1969} requires $\tangent^\circ=\linear^\circ$ and guarantees the KKT conditions at local minimizers. Abadie's constraint qualification \cite{Abadie1967} requires the stronger equality $\tangent=\linear$. We denote the set of Lagrange multipliers at $\xs$ by $\Lambda(\xs)$.

The linear independence constraint qualification (LICQ) holds at $\xs$ if $\{\nabla h_i(\xs)\}_{i=1}^m \cup\{\nabla g_j(\xs)\}_{j\in\mathcal A(\xs)}$ is linearly independent. At a local minimizer, LICQ guarantees the uniqueness of the Lagrange multiplier.

A weaker condition is MFCQ \cite{Mangasarian1967} which holds at   $\xs$ if   $\{\nabla h_{i}(\xs)\}_{i=1}^{m}$ is linearly independent and there exists a direction $d \in \Rn$ such that $\nabla h_{i}(\xs)^{\top}d = 0$, $i=1,\ldots,m$ and $\nabla g_{j}(\xs)^{\top}d < 0$, for all $j \in \mathcal {A}(\xs)$. By Farkas' Lemma, we can rewrite  MFCQ as follows: MFCQ holds at $\xs$ if, and only if $$\sum_{i=1}^{m} \lambda_{i}\nabla h_{i}(\xs) + \sum_{j \in \mathcal {A}(\xs)} \mu_{j} \nabla g_{j}(\xs) = 0, \ \mu_{j} \geq 0,$$implies $\lambda_{i} = \mu_{j} = 0$, for all $i=1,\ldots,m$, $j\in \mathcal {A}(\xs)$.  MFCQ does not guarantee uniqueness of Lagrange multipliers, but ensures that the multiplier set is bounded \cite{Gauvin1977}.

\paragraph{SSOC and WSOC} Let $\xs$ be a KKT point of \eqref{NLP} associated with the Lagrange multiplier $(\lambda, \mu) \in \R^{m}\times \R_{+}^{p}$. The \emph{Critical Cone} $C_\Omega(\xs)$ is given by
\begin{displaymath}
    C_\Omega(\xs) := \left\{ \begin{tabular}{c|cll}
                & $\nabla f(\xs)^{\top} d =0$,            &   \\
$d \in \R^n$    & $\nabla h_{i}(\xs)^{\top} d = 0$        &\mbox{for } $i = 1,\ldots,m,$\\
			    & $\nabla g_{j}(\xs)^{\top} d \leq 0$     &\mbox{for } $j \in \mathcal {A}(\xs)$\\
\end{tabular}  \right\}.
\end{displaymath}

We say that $(\xs,\lambda,\mu)$ satisfies the \emph{Strong Second-Order Necessary Condition} (SSOC) if
\begin{equation}\label{ssoc}
d^{\top}\left(\nabla^{2}f(\xs) + \sum_{i=1}^{m}\lambda_{i}\nabla^{2}h_{i}(\xs) + \sum_{j \in \mathcal {A}(\xs)}\mu_{j}\nabla^{2}g_{j}(\xs) \right)d \geq 0, \ \forall d \in C_\Omega(\xs).
\end{equation}
If the inequality in \eqref{ssoc} is strict for every nonzero $d\in C_\Omega(\xs)$, then $\xs$ is a strict local minimizer \cite[Theorem~12.6]{Nocedal2006}. If instead of considering the directions $d$ at the critical cone in \eqref{ssoc}, we consider $d$ at the Critical Subspace $S_\Omega(\xs)$ given by
\begin{displaymath}
    S_\Omega(\xs) := \left\{ \begin{tabular}{c|cll}
\multirow{2}{*}{$d \in \Rn$}    & $\nabla h_{i}(\xs)^{\top} d = 0$        &\mbox{for } $i = 1,\ldots,m,$\\
			                    & $\nabla g_{j}(\xs)^{\top} d = 0$     &\mbox{for } $j \in \mathcal {A}(\xs)$\\
\end{tabular}  \right\},
\end{displaymath}
then we say that the \emph{Weak Second-Order Necessary Condition} (WSOC) holds at $(\xs,\lambda,\mu)$.

At a local minimizer, LICQ guarantees SSOC \cite[Theorem~12.5]{Nocedal2006}. Under MFCQ, the multiplier in second-order necessary conditions may depend on the critical direction \cite{Bonnans2000}, and even WSOC may fail \cite{Arutyunov1991,Anitescu2000}. It means that all constraint qualifications implied by MFCQ also do not imply even WSOC.  In particular, MFCQ requires a direction tangent to the equality constraints that strictly decreases every active inequality constraint. This requirement excludes formulations containing opposite active inequalities, even in linear programming \cite[Appendix]{haeser_behavior_2021}. In order to deal with problems with this type of constraints with a practical second-order property, we need to consider other constraint qualifications.

We say that the \emph{Constant Rank Constraint Qualification} (CRCQ) \cite{Janin1984a} holds at a feasible point $\xs$, if there exists a neighborhood $V$ of $\xs$, such that for all subsets $I\subseteq \{1,\ldots,m\}$, $J \subseteq \mathcal {A}(\xs)$, the rank of $\{\nabla h_{i}(x)\}_{i \in I} \cup \{\nabla g_{j}(x) \}_{j \in J}$ remains constant for all $x \in V$. CRCQ is independent of MFCQ and strictly weaker than LICQ \cite{Janin1984a}. At local minimizers, it also guarantees SSOC for every multiplier \cite{Andreani2010b}. The same conclusion holds under relaxed CRCQ (RCRCQ) \cite{Minchenko2011b}, which weakens CRCQ by requiring constant rank only for families containing all equality gradients and an arbitrary subset of active inequality gradients.

Recently, inspired by the classical second-order constraint qualification of McCormick \cite{McCormick1967}, a constraint qualification based on curves was defined for \eqref{NLP} in \cite{fazzio2022note}.
\begin{definition}\label{Ref.--McCormick}
We say that the Reformulated-McCormick condition (Ref.--McCormick) holds at a feasible point $\xs$ if, for every direction $d\in\linear$, there exist $\varepsilon>0$ and a twice differentiable curve $\xi:[0,\varepsilon)\to\Rn$ such that $\xi(0)=\xs$, $\xi'(0)=d$ and, for all $t\in(0,\varepsilon)$,
\begin{eqnarray*}
h_{i}(\xi(t)) &=& 0, \quad i=1,\ldots,m,\\
g_{j}(\xi(t)) &=& 0, \quad j\in\mathcal{A}(\xs) \ \textnormal{ such that } \nabla g_{j}(\xs)^{\top}d=0,\\
g_{j}(\xi(t)) &<& 0, \quad j\in\mathcal{A}(\xs) \ \textnormal{ such that } \nabla g_{j}(\xs)^{\top}d<0.
\end{eqnarray*}
\end{definition}

Ref.--McCormick is strictly weaker than RCRCQ \cite{fazzio2022note} and has the following second-order consequence.
\begin{theorem}[{\cite[Theorem 2.1]{fazzio2022note}}]\label{Ref_imply_ssoc}
Suppose that $\xs\in \Omega$ is  a local minimizer of \eqref{NLP} and that Ref.--McCormick holds at $\xs$. Then $\xs$ is a KKT  point and for every $(\lambda,\mu)\in \Lambda(\xs)$, SSOC  holds.
\end{theorem}

While Ref.--McCormick guarantees SSOC for every multiplier, MFCQ alone does not ensure even WSOC. Additional rank assumptions can recover this weaker condition. MFCQ already ensures constant rank of the equality gradients near $\xs$, so the additional control concerns the active inequality gradients.

Define $ M(x):=[\,\nabla h(x)\,\nabla g_{\mathcal A(\xs)}(x)\,].$ Note that the Weak Constant Rank (WCR) condition requires $M(x)$ to have constant rank near $\xs$. Although WCR alone is not a constraint qualification, together with MFCQ it guarantees WSOC for some multiplier \cite{Andreani2007b}. More generally, at a local minimizer satisfying KKT, WCR guarantees WSOC for every multiplier \cite[Theorem~3.2]{Andreani2010b}.

A weaker rank requirement allows the rank to increase by at most one:
\begin{equation}\label{rank_hip}
\operatorname{rank}M(x) \leq \operatorname{rank}M(\xs)+1 \qquad \text{for all }x\text{ near }\xs.
\end{equation}
In \cite{Andreani2007b}, the authors conjectured that, together with MFCQ, this condition guarantees WSOC for some multiplier at a local minimizer. Partial results were obtained in \cite{Behling2018,haeser2017extension}, and the full result was established in \cite{mascarenhas2019simple} and in \cite{smoothSVD} a direct proof was given. See the extended version of \cite{Behling2018} for the history of the conjecture. In Theorem~\ref{mfcq_reduction}, we extend this result from MFCQ to C-CRSC.

Unlike WCR, which controls all active gradients, the Constant Rank of the Subspace Component (CRSC) condition \cite{Andreani2012a} concerns only the equality gradients and those indexed by
$$ J_-(\xs):=\{j\in\mathcal A(\xs)\mid -\nabla g_j(\xs)\in\linear^\circ\}. $$
We also define $J_+(\xs):=\mathcal A(\xs)\setminus J_-(\xs)$. The gradients of the equality constraints and the inequalities indexed by $J_-(\xs)$ generate the subspace component of $\linear^\circ$. CRSC holds at $\xs$ if   $ \{\nabla h_i(x)\}_{i=1}^m \cup\{\nabla g_j(x)\}_{j\in J_-(\xs)}$ has constant rank near $\xs$.

CRSC is implied by both CRCQ and MFCQ, but alone guarantees neither WSOC nor SSOC. Its constrained version, C-CRSC \cite{andreani2025c}, ensures a locally equivalent formulation satisfying MFCQ. This reduction suggests deriving second-order conditions for the reduced problem and determining when they remain valid for the original formulation. Section~\ref{sec:reduction_cq_and_wsoc} recalls MFCQ-reducibility and C-CRSC and examines the role of the latter in ensuring this transfer.

\subsection{Auxiliary results}
We collect auxiliary results used in the subsequent proofs.

\begin{lemma}\label{lem:level_set_curves}
Let $D\subseteq\R^n$ be open, let $F:D\to\R^q$ be of class $C^2$, and let $H$ consist of a subset of the components of $F$. Fix $\xs\in D$ and define $ \mathcal M:=\{x\in D:H(x)=H(\xs)\}$. Suppose that $DH$ has constant rank near $\xs$ and that $DF$ has constant rank on $\mathcal M$ near $\xs$. Then, for every $d\in\ker DF(\xs)$, there exist $\varepsilon>0$ and a $C^2$ curve $\xi:(-\varepsilon,\varepsilon)\to D$ such that
$$ \xi(0)=\xs,\qquad \xi'(0)=d,\qquad F(\xi(t))=F(\xs) \quad \forall t\in(-\varepsilon,\varepsilon). $$
\end{lemma}

\begin{proof}
Let $r:=\operatorname{rank}DH(\xs)$. By the constant-rank theorem, $\mathcal M$ is locally a $C^2$ manifold of dimension $n-r$. Choose a local parametrization $\psi:Y\subseteq\R^{n-r}\to\mathcal M$ with $\psi(y^*)=\xs$, and set $\widetilde F:=F\circ\psi$.

For $x=\psi(y)$, write $P:=D\psi(y)$ and $B:=DF(x)^\top$. Since $H$ consists of components of $F$, $ \ker P^\top =T_{\mathcal M}(x)^\perp =\operatorname{Image}DH(x)^\top \subseteq\operatorname{Image}B. $ Since, $\operatorname{rank}D\widetilde F(y) =\operatorname{rank}(P^\top B)=\dim\operatorname{Image}B -\dim\bigl(\operatorname{Image}B\cap\ker P^\top\bigr)$, we obtain
$$ \operatorname{rank}D\widetilde F(y) = \operatorname{rank}DF(x)-r.$$
Thus, $D\widetilde F$ has constant rank near $y^*$.

Let $d\in\ker DF(\xs)$. Since $DH(\xs)d=0$, we have $d\in T_{\mathcal M}(\xs)$, so there exists $v\in\R^{n-r}$ with $D\psi(y^*)v=d$. Moreover, $ D\widetilde F(y^*)v=DF(\xs)d=0$. By the constant-rank theorem \cite[Proposition~2.2]{Janin1984a}, the level set $\widetilde F^{-1}(\widetilde F(y^*))$ is locally a $C^2$ manifold with tangent space $\ker D\widetilde F(y^*)$ at $y^*$. Hence there exists a $C^2$ curve $\gamma$ in this level set such that $\gamma(0)=y^*$ and $\gamma'(0)=v$. The curve $\xi:=\psi\circ\gamma$ has the required properties.
\end{proof}
\section{MFCQ-type constraint qualifications and second-order optimality conditions}
In this section, we first recall the notion of MFCQ-reducibility and the C-CRSC condition. We study the geometric and second-order properties preserved under MFCQ reductions, derive WSOC, and identify additional directional assumptions ensuring SSOC.

\subsection{MFCQ reductions and WSOC}\label{sec:reduction_cq_and_wsoc}

The notion of MFCQ-reducibility was introduced in \cite{andreani2025c}. Roughly speaking, it requires the existence of a subsystem that locally describes the same feasible set as the original formulation and satisfies MFCQ at the reference point. In particular, some constraints belonging to the subspace component may be treated as equalities in the reduced formulation without altering the local feasible geometry.

\begin{definition}[cf. Definition 3.1, \cite{andreani2025c}]
We say that $x^*\in \Omega$ satisfies the \emph{MFCQ-reducibility} condition if there exist subsets $I\subseteq \{1,\ldots,m\}$ and $J_=\subseteq J_-(x^*)$ such that for some $\delta>0$, the set
\begin{equation}\label{Omegared}
\Omega' = \{x\in \mathbb R^n\mid h_{I}(x)=0, \ g_{J_=}(x) = 0, \ g_{J_+(\xs)}(x) \leq 0 \}
\end{equation}
satisfies $ \Omega\cap B_\delta(x^*) = \Omega'\cap B_\delta(x^*)\quad\text{and}\quad   \text{MFCQ holds }\text{for } \Omega' \text{ at } x^*. $
\end{definition}

\begin{remark}
The original definition in \cite{andreani2025c} allows an arbitrary subset of inequalities in the reduced system. By \cite[Theorem~3.4]{andreani2025c}, these can always be chosen as those indexed by $J_+(\xs)$, yielding the equivalent formulation above.
\end{remark}

Several established constraint qualifications imply this reduction property. Among the sufficient conditions currently known, \textit{C-CRSC} is, to the best of our knowledge, the weakest one proposed to date.  We next recall its formal definition, whose stronger variant will be developed in greater detail in the following sections.

\begin{definition}[Definition 4.1, \cite{andreani2025c}]\label{def:c-crsc}
A feasible point $\xs\in \Omega$ satisfies the \emph{constrained CRSC} (C-CRSC) condition if there exist   sets of indexes $\mathcal I\subseteq \{1,\ldots,m\}$ and $\mathcal J\subseteq J_{-}(\xs)$ such that the following conditions hold:

\begin{enumerate}
    \item the rank of $\{\nabla h_\mathcal{I}(x),\nabla g_{\mathcal{J}}(x)\}$ remains constant in a neighborhood of $\xs$;
    \item for each $j\in \mathcal{J}$, there exist multipliers $\lambda_{\mathcal I}\in\R^{|\mathcal I|}$ and $\mu_{\mathcal J}\in \R^{|\mathcal J|}_+$ such that $$-\nabla g_j(\xs)= \nabla h_{\mathcal I}(\xs)\lambda_{\mathcal I}+\nabla g_{\mathcal J}(\xs)\mu_{\mathcal J};$$
    \item there exists $\delta>0$ such that the rank of $\{\nabla h_{1,\ldots,m}(x),\nabla g_{J_-(\xs)}(x)\}$ remains constant for all $x$ in $\mathcal{M}:=\{h_{\mathcal I}(x)=0, \, g_{\mathcal J}(x)=0\}\cap B_\delta(\xs)$.
\end{enumerate}
\end{definition}

The role of the three conditions in Definition~\ref{def:c-crsc} can be understood directly from the reduction perspective. Item~1 defines a smooth local manifold, while item~2 ensures that the selected inequalities belong to the equality-type component. Item~3 requires constant rank of the full subspace component only on this manifold.

\begin{theorem}[{\cite[Theorem~4.1]{andreani2025c}}]\label{thm:c-crsc-reduction}
If C-CRSC holds at $\xs$, then $\xs$ satisfies MFCQ-reducibility.
\end{theorem}

We first identify the first-order objects preserved by the reduction.

\begin{lemma}\label{connes}
Assume that $x^*\in \Omega$ satisfies MFCQ-reducibility and let $\Omega'$ be a reduction of $\Omega$ around $x^*$. Then $\mathcal{L}_{\Omega}(x^*)=\mathcal{L}_{\Omega'}(x^*)$, $C_{\Omega}(x^*)=C_{\Omega'}(x^*)$ and $S_{\Omega}(x^*)=S_{\Omega' }(x^*)$.
\end{lemma}

\begin{proof}
Since $C_\Omega(x^*)=\mathcal{L}_{\Omega}(x^*)\cap \{\nabla f(x^*)\}^{\perp}$ and \cite[Lemma 3.1]{andreani2025c} ensures that $\mathcal{L}_{\Omega}(x^*)=\mathcal{L}_{\Omega'}(x^*)$, we obtain that the critical cones of $\Omega$ and $\Omega'$ coincide at $x^*$. Let us show that the same occurs for the critical subspaces. It is obvious that $S_{\Omega}(x^*)\subset S_{\Omega'}(x^*)$. For the opposite inclusion, recall that $\nabla g_j(x^*)^{\top}d = 0$ for all $j\in J_-(x^*)$ and all $d\in \mathcal{L}_{\Omega}(x^*)$. Therefore, for any $d\in S_{\Omega'}(x^*)$, by the inclusion $S_{\Omega'}(x^*)\subset \mathcal{L}_{\Omega'}(x^*)=\mathcal{L}_{\Omega}(x^*)$, we have $\nabla h_i(x^*)^{\top}d=0$ for $i=1,\ldots,m$, and $\nabla g_j(x^*)^{\top}d=0$ for $j\in J_-(x^*)\cup J_+(\xs)=\mathcal {A}(x^*)$. Hence, $d\in S_{\Omega}(x^*)$, proving that $S_{\Omega'}(x^*)\subset S_{\Omega}(x^*)$.
\end{proof}

Preservation of the critical cone and subspace alone does not ensure second-order transfer. The next lemma provides the required consistency of the constraint Hessians under C-CRSC.

\begin{lemma}[Second-order invariance under C-CRSC]
\label{lem:c_crsc_second_order_invariance}
Suppose that C-CRSC holds at $x^*$. Let $\alpha\in\mathbb R^m$ and $\beta\in\mathbb R^{|J_-(x^*)|}$ satisfy
$$ \sum_{i=1}^m \alpha_i\nabla h_i(x^*) + \sum_{j\in J_-(x^*)}\beta_j\nabla g_j(x^*) =0. $$
Then
$$ d^\top \left( \sum_{i=1}^m \alpha_i\nabla^2h_i(x^*) + \sum_{j\in J_-(x^*)}\beta_j\nabla^2g_j(x^*) \right)d =0, \qquad \forall d\in \mathcal{L}_\Omega(x^*). $$
\end{lemma}
\begin{proof}
Let $\mathcal I$ and $\mathcal J$ satisfy Definition~\ref{def:c-crsc}, and set $ H(x):=\bigl(h_{\mathcal I}(x),g_{\mathcal J}(x)\bigr)$ and $ F(x):=\bigl(h(x),g_{J_-(\xs)}(x)\bigr). $ Since $\mathcal J\subseteq J_-(\xs)$, $H$ consists of components of $F$. Items~1 and~3 of C-CRSC give the rank assumptions of Lemma~\ref{lem:level_set_curves}. Fix $d\in\linear$. Every equality gradient and every gradient indexed by $J_-(\xs)$ is orthogonal to $d$, so $DF(\xs)d=0$. The lemma therefore provides a $C^2$ curve $\xi$ with $\xi(0)=\xs$, $\xi'(0)=d$, and $F(\xi(t))=F(\xs)$.

Let $\eta:=(\alpha,\beta)$. By assumption, $DF(\xs)^\top\eta=0$. Differentiating $\eta^\top F(\xi(t))$ twice at zero gives
$$ 0= d^\top\left( \sum_{i=1}^m\alpha_i\nabla^2h_i(\xs) +\sum_{j\in J_-(\xs)}\beta_j\nabla^2g_j(\xs) \right)d +\eta^\top DF(\xs)\xi''(0). $$
The last term vanishes, proving the claim.
\end{proof}
\begin{theorem}\label{mfcq_reduction}
Let $x^*$ be a local minimizer of \eqref{NLP}. Assume that C-CRSC holds at $x^*$ and that $  \operatorname{rank}M(x) \leq \operatorname{rank}M(x^*)+1$ for every $x$ in a neighborhood of $x^*$. Then there exists a Lagrange multiplier $ (\bar\lambda,\bar\mu)\in\Lambda(x^*) $ such that  WSOC holds at $x^*$.
\end{theorem}
\begin{proof}
Since C-CRSC implies MFCQ-reducibility (Theorem~\ref{thm:c-crsc-reduction}), there exist index sets $I\subseteq\{1,\ldots,m\}$, $J_=\subseteq J_-(x^*),$ such that the reduced feasible set
$$ \Omega' := \left\{ x\in\mathbb R^n \;\middle|\; h_i(x)=0,\ i\in I,\quad g_j(x)=0,\ j\in J_=,\quad g_j(x)\leq0,\ j\in J_+(x^*) \right\}$$
coincides locally with $\Omega$, and MFCQ holds for $\Omega'$ at $x^*$. Moreover, by Lemma~\ref{connes}, $ \mathcal{L}_{\Omega'}(x^*)=\mathcal{L}_\Omega(x^*)$ and $ S_{\Omega'}(x^*)=S_\Omega(x^*)$.

Consider $ E := \operatorname{span} \left( \{\nabla h_i(x^*)\}_{i\in I} \cup \{\nabla g_j(x^*)\}_{j\in J_=} \right). $ Because MFCQ holds for the reduced problem, $E=\mathcal{L}_{\Omega'}(x^*)^\perp$. In fact, the   inclusion $E\subset \mathcal{L}_{\Omega'}(x^*)^\perp $ is immediate. Conversely, let $y\in \mathcal{L}_{\Omega'}(x^*)^\perp$. By MFCQ, there exists $z\in\mathbb R^n$ such that $A^\top z=0$ and $B^\top z<0$, where $A=[\nabla h_I(x^*),\,\nabla g_{J_=}(x^*)]$ and $B=[\nabla g_{J_+}(x^*)]$. Let $v\in\ker A^\top$. For sufficiently large $\alpha>0$, we have $A^\top(v+\alpha z)=0$ and $B^\top(v+\alpha z)\leq0. $ Hence, $ v+\alpha z\in \mathcal{L}_{\Omega'}(x^*)$ and $\alpha z\in \mathcal{L}_{\Omega'}(x^*). $

Since $y\in \mathcal{L}_{\Omega'}(x^*)^\perp$, it follows that $y^\top v = y^\top(v+\alpha z)-y^\top(\alpha z) = 0$. As $v\in\ker A^\top$ was arbitrary, we obtain $ y\in(\ker A^\top)^\perp =\operatorname{Image}A =E$. Thus, $E=\mathcal L_{\Omega'}(\xs)^\perp =\linear^\perp$, where the second equality follows from Lemma~\ref{connes}.

Now define $\bar M(x) := \left[ \nabla h_I(x),\, \nabla g_{J_=}(x),\, \nabla g_{J_+(x^*)}(x) \right]$. Every column of $\bar M(x^*)$ is a column of $M(x^*)$, so $\operatorname{Image}\bar M(x^*) \subseteq \operatorname{Image}M(x^*)$. Conversely, every equality gradient $\nabla h_i(x^*)$ is orthogonal to $\mathcal{L}_\Omega(x^*)$, and the same holds for every $\nabla g_j(x^*)$, $j\in J_-(x^*)$, by the definition of $J_-(x^*)$. Therefore, all these gradients belong to $ \mathcal{L}_\Omega(x^*)^\perp=E \subseteq\operatorname{Image}\bar M(x^*)$. The remaining columns of $M(x^*)$, corresponding to $J_+(x^*)$, are already columns of $\bar M(x^*)$. Hence, $ \operatorname{Image}M(x^*) \subseteq \operatorname{Image}\bar M(x^*)$. Thus, $ \operatorname{Image}\bar M(x^*) = \operatorname{Image}M(x^*)$, and therefore $\operatorname{rank}\bar M(x^*) = \operatorname{rank}M(x^*). $

In addition, every column of $\bar M(x)$ is a column of $M(x)$. Therefore,
$$\operatorname{rank}\bar M(x) \leq \operatorname{rank}M(x) \leq \operatorname{rank}M(x^*)+1 = \operatorname{rank}\bar M(x^*)+1 $$
for every $x$ sufficiently close to $x^*$. Applying   \cite[Theorem~2.1]{mascarenhas2019simple} (see also \cite[Theorem~7.1]{smoothSVD}) to the reduced problem, there exist multipliers $ \lambda\in\mathbb R^{|I|}$, $\nu\in\mathbb R^{|J_=|}$, $\mu\in\mathbb R_+^{|J_+(x^*)|} $ such that
\begin{equation}\label{eq:kkt_reduced}
\nabla f(x^*) + \sum_{i\in I}\lambda_i\nabla h_i(x^*) + \sum_{j\in J_=}\nu_j\nabla g_j(x^*) + \sum_{j\in J_+(x^*)}\mu_j\nabla g_j(x^*) =0
\end{equation}
and for all $d\in S_{\Omega'}(x^*)$,
\begin{equation}\label{eq:wsoc_reduced}
d^\top\Bigg( \nabla^2f(x^*) + \sum_{i\in I}\lambda_i\nabla^2h_i(x^*) + \sum_{j\in J_=}\nu_j\nabla^2g_j(x^*)  + \sum_{j\in J_+(x^*)}\mu_j\nabla^2g_j(x^*) \Bigg)d \geq0.
\end{equation}

It remains to transform the equality multipliers of the reduced problem into valid inequality multipliers for the original problem. Set
$$ q := \sum_{i\in I}\lambda_i\nabla h_i(x^*) + \sum_{j\in J_=}\nu_j\nabla g_j(x^*). $$
Since $q\in E=\mathcal{L}_\Omega(x^*)^\perp \subseteq \mathcal{L}_\Omega(x^*)^\circ$, the polar representation of the linearized cone yields $\bar\lambda\in\mathbb R^m$ and $\widetilde\mu_j\geq0$, $j\in \mathcal A(\xs)$, such that
$$ q = \sum_{i=1}^m\bar\lambda_i\nabla h_i(x^*) + \sum_{j\in \mathcal A(\xs)}\widetilde\mu_j\nabla g_j(x^*). $$

Let $z$ be the MFCQ direction for the reduced problem. Since $\mathcal{L}_{\Omega'}(x^*)=\mathcal{L}_\Omega(x^*)$, we have
$$ \nabla h_i(x^*)^\top z=0,\quad \nabla g_j(x^*)^\top z=0,\quad j\in J_-(x^*),\,\text{ and}\quad \nabla g_j(x^*)^\top z<0,\quad j\in J_+(x^*). $$
Moreover, $q\in \mathcal{L}_\Omega(x^*)^\perp$, which implies $\widetilde\mu_j=0, \, \forall j\in J_+(x^*)$. Therefore,
\begin{equation}\label{eq:multiplier_lifting}
q = \sum_{i=1}^m\bar\lambda_i\nabla h_i(x^*) + \sum_{j\in J_-(x^*)}\bar\mu_j\nabla g_j(x^*), \qquad \bar\mu_j:=\widetilde\mu_j\geq0.
\end{equation}
For $j\in J_+(x^*)$, set $\bar\mu_j:=\mu_j$, and set $\bar\mu_j:=0$ for every inactive inequality. From \eqref{eq:kkt_reduced} and \eqref{eq:multiplier_lifting}, we obtain that $(\bar\lambda,\bar\mu)$ is a KKT multiplier at $x^*$. Define the extensions

$$ \widehat\lambda_i:= \begin{cases} \lambda_i,& i\in I,\\ 0,& i\notin I, \end{cases} \qquad \widehat\nu_j:= \begin{cases} \nu_j,& j\in J_=,\\ 0,& j\in J_-(x^*)\setminus J_=. \end{cases} $$

Equation \eqref{eq:multiplier_lifting} gives $ \sum_{i=1}^m (\bar\lambda_i-\widehat\lambda_i)\nabla h_i(x^*) + \sum_{j\in J_-(x^*)} (\bar\mu_j- \widehat\nu_j)\nabla g_j(x^*) =0$. By Lemma~\ref{lem:c_crsc_second_order_invariance}, for every $d\in S_\Omega(x^*)$,
\begin{multline*}
d^\top\biggl(\sum_{i=1}^m \bar\lambda_i\nabla^2 h_i(x^*) + \sum_{j\in J_-(x^*)}\bar\mu_j\nabla^2 g_j(x^*)\biggr)d\\
= d^\top\biggl(\sum_{i\in I}\lambda_i\nabla^2 h_i(x^*) + \sum_{j\in J_=}\nu_j\nabla^2 g_j(x^*)\biggr)d.
\end{multline*}
Since $\bar\mu_j=\mu_j$ for all  $j\in J_+(x^*)$, we conclude that  $d^\top\nabla_{xx}^2L(x^*,\bar\lambda,\bar\mu)d$ is equal to
\begin{align*}
  d^\top\Bigg(\nabla^2f(x^*) + \sum_{i\in I}\lambda_i\nabla^2h_i(x^*)+ \sum_{j\in J_=}\nu_j\nabla^2g_j(x^*) + \sum_{j\in J_+(x^*)}\mu_j\nabla^2g_j(x^*) \Bigg)d
\end{align*}
for every $d\in S_{\Omega'}(x^*)$. Consequently, by \eqref{eq:wsoc_reduced}, $d^\top\nabla_{xx}^2L(x^*,\bar\lambda,\bar\mu)d\ge0$ for every $d\in S_{\Omega'}(x^*)=S_\Omega(x^*)$. Therefore, WSOC holds for the original problem.
\end{proof}
\begin{corollary}
Let $x^*$ be a local minimizer of \eqref{NLP}. Each of C-CRSC, CRSC, Relaxed-CPLD~\cite{Andreani2012} and CPLD~\cite{Qi2000}, together with $\operatorname{rank}(M(x))\leq \operatorname{rank}(M(x^*))+1$ for all $x$ in a neighborhood of $x^*$, implies that WSOC holds at $x^*$ for some Lagrange multiplier.
\end{corollary}
\begin{proof}
CPLD implies Relaxed-CPLD \cite{Andreani2012}, Relaxed-CPLD implies CRSC \cite{Andreani2012a}, and CRSC implies C-CRSC \cite{andreani2025c}. Thus, under any of the conditions in the statement, both C-CRSC and the rank-plus-one assumption hold, and the conclusion follows from Theorem~\ref{mfcq_reduction}.
\end{proof}
\begin{corollary}
[Second-order transfer under C-CRSC] Suppose that C-CRSC holds at $\xs$, and let $\Omega'$ be an MFCQ reduction as in \eqref{Omegared}. For every Lagrange multiplier of either formulation, there exists a multiplier of the other formulation with the same Lagrangian quadratic form on $\linear$. Consequently, SSOC holds for some (respectively, every) multiplier of the original problem if and only if it holds for some (respectively, every) multiplier of the reduced problem.
\end{corollary}
\begin{proof}
Let $L'$ denote the Lagrangian of the reduced problem. The multiplier construction in the proof of Theorem~\ref{mfcq_reduction} uses neither the rank-plus-one assumption nor \eqref{eq:wsoc_reduced}. Thus, every reduced multiplier $(\lambda,\nu,\mu)$ yields $(\bar\lambda,\bar\mu)\in\Lambda(\xs)$. Since Lemma~\ref{lem:c_crsc_second_order_invariance} holds on $\linear$, the same argument gives
$$ d^\top\nabla_{xx}^2L'(\xs,\lambda,\nu,\mu)d = d^\top\nabla_{xx}^2L(\xs,\bar\lambda,\bar\mu)d \qquad \forall d\in\linear. $$

Conversely, let $(\lambda,\mu)\in\Lambda(\xs)$. As established in that proof,
$$ E:=\operatorname{span}\bigl( \{\nabla h_i(\xs)\}_{i\in I} \cup\{\nabla g_j(\xs)\}_{j\in J_=} \bigr)=\linear^\perp. $$
Every equality gradient and every gradient indexed by $J_-(\xs)$ belongs to $E$. Hence there exist $\tilde\lambda$ and $\tilde\nu$ such that
$$ \sum_{i=1}^m\lambda_i\nabla h_i(\xs) +\sum_{j\in J_-(\xs)}\mu_j\nabla g_j(\xs) = \sum_{i\in I}\tilde\lambda_i\nabla h_i(\xs) +\sum_{j\in J_=}\tilde\nu_j\nabla g_j(\xs). $$
Stationarity then shows that $(\tilde\lambda,\tilde\nu,\mu_{J_+(\xs)})$ is a reduced multiplier. Lemma~\ref{lem:c_crsc_second_order_invariance} again gives equality of the Lagrangian quadratic forms on $\linear$.

The SSOC equivalences follow from these two transfers and $C_{\Omega'}(\xs)=C_\Omega(\xs)\subseteq\linear$ by Lemma~\ref{connes}.
\end{proof}
The rank-plus-one assumption is used to obtain WSOC for the reduced problem, whereas C-CRSC ensures the second-order transfer. MFCQ-reducibility alone does not suffice: the following example shows that a locally equivalent reduction may satisfy WSOC while the original formulation does not.
\begin{example}[MFCQ-reducibility does not imply WSOC]\label{ex:mfcq_reducibility_not_wsoc}
Consider the problem of minimizing $f(x):=-x_1$ subject to $h(x):=x_1^2x_2=0$,  $g_1(x):=-x_1\leq0$, and  $g_2(x):=x_1-(x_2-1)^2\leq0$, and let $x^*:=(0,1)$.

As observed in \cite[Example~3.1]{andreani2025c}, the feasible set is locally reducible around $x^*$. Indeed, in $B_{1/2}(x^*)$, the equality $h(x)=0$ implies $x_1=0$, and hence $ \Omega\cap B_{1/2}(x^*) = \left\{x\in B_{1/2}(x^*):x_1=0\right\}$. Therefore, $ \Omega' := \left\{x\in\mathbb R^2:-x_1=0\right\}$ is a valid local reduction of $\Omega$ around $x^*$, and MFCQ, actually LICQ, clearly holds for this reduced description. Thus, the original problem satisfies MFCQ-reducibility at $x^*$.

Moreover, $f(x)=0$ for every feasible point sufficiently close to $x^*$. Hence, $x^*$ is a local minimizer and since $x^*\in \Omega'$ satisfies LICQ, we have that WSOC is valid at $x^*$. However, WSOC does not hold for the original constraint description. The stationarity condition at $x^*$ is
$$ \nabla f(x^*) + \lambda\nabla h(x^*) + \mu_1\nabla g_1(x^*) + \mu_2\nabla g_2(x^*) =0, $$
where $\mu_1,\mu_2\geq0$. Since $ \nabla f(x^*)=(-1,0)$, $\nabla h(x^*)=(0,0)$, $\nabla g_1(x^*)=(-1,0)$, $\nabla g_2(x^*)=(1,0)$, stationarity reduces to $-1-\mu_1+\mu_2=0$. Consequently, $\mu_2=1+\mu_1\geq1$ for every multiplier vector satisfying the KKT conditions.

The critical subspace of the original problem is $ S_\Omega(x^*) = \left\{d\in\mathbb R^2:d_1=0\right\}$. In particular, $d:=(0,1)\in S_\Omega(x^*)$. At $x^*$, we have

$$ d^\top\nabla^2 h(x^*)d=0, \qquad d^\top\nabla^2 g_1(x^*)d=0, \qquad d^\top\nabla^2 g_2(x^*)d=-2. $$
Therefore, for every KKT multiplier, $d^\top\nabla_{xx}^2L(x^*,\lambda,\mu)d = -2\mu_2 <0$. Thus, no multiplier vector associated with the original formulation satisfies WSOC, even though the feasible set admits a locally equivalent reduction satisfying LICQ.

The rank-plus-one assumption also holds, since $\operatorname{rank}M(\xs)=1$ and $\operatorname{rank}M(x)\leq2$. Therefore, C-CRSC fails at $\xs$ by Theorem~\ref{mfcq_reduction}.
\end{example}

\subsection{The directional rank gap for SSOC}\label{sec:directional_rank_gap_ssoc}
For $d\in\mathcal L_\Omega(\xs)$, define
$$ J_d(\xs):=\{j\in\mathcal A(\xs)\mid \nabla g_j(\xs)^\top d=0\}, \qquad J_0(\xs):=\bigcup_{d\in\mathcal L_\Omega(\xs)\setminus\{0\}}J_d(\xs). $$
By \cite[Lemma~3.2]{Minchenko2019}, $ J_-(\xs)=\{j\in\mathcal A(\xs)\mid \nabla g_j(\xs)^\top d=0 \text{ for every }d\in\mathcal L_\Omega(\xs)\}$. Thus, for every $d\in\mathcal L_\Omega(\xs)$, $ J_d(\xs)=J_-(\xs)\cup\bigl(J_d(\xs)\cap J_+(\xs)\bigr)$.

The constraints in $J_-(\xs)$ are tangent to every linearized direction; those in $J_d(\xs)\cap J_+(\xs)$ are tangent to $d$ but not to every linearized direction. For WSOC, the relevant matrix is $M(x) =[\,\nabla h(x)\,\nabla g_{\mathcal A(\xs)}(x)\,]$ from \eqref{rank_hip}. For SSOC, it is the direction-dependent submatrix $ M_d(x):=[\,\nabla h(x)\,\nabla g_{J_d(\xs)}(x)\,]$. The rank-plus-one assumption on $M(x)$ used for WSOC does not guarantee constant rank of $M_d(x)$ near $\xs$. MFCQ does not provide this rank control either: it ensures a strict descent direction for all active inequalities but does not control the gradients tangent to a given critical direction. The next proposition identifies a configuration in which SSOC nevertheless holds for every Lagrange multiplier.
\begin{proposition}%
\label{prop:ccrsc_single_directional_constraint}
Let $\xs$ be a local minimizer of \eqref{NLP} satisfying C-CRSC. Assume that $ \left|J_d(\xs)\cap J_+(\xs)\right|\leq 1$ for all   $d\in C_\Omega(\xs)\setminus\{0\}. $ Then SSOC holds at $\xs$ for every Lagrange multiplier in $\Lambda(\xs)$.
\end{proposition}
\begin{proof}
By C-CRSC, there exist index sets $I\subseteq\{1,\ldots,m\}$ and $J_=\subseteq J_-(\xs)$ such that the reduced feasible set
$$ \Omega' = \left\{ x\in\mathbb R^n \;\middle|\; h_i(x)=0,\ i\in I,\quad g_j(x)=0,\ j\in J_=,\quad g_j(x)\leq0,\ j\in J_+(\xs) \right\} $$
coincides locally with $\Omega$, and MFCQ holds for $\Omega'$ at $\xs$. Moreover, by \cite[Theorem~4.1]{andreani2025c}, the local equality property associated with C-CRSC gives $g_j(x)=0$ for every $j\in J_-(\xs)$ and every $x\in\Omega$ sufficiently close to $\xs$.

Fix $(\lambda,\mu)\in\Lambda(\xs)$ and $d\in C_\Omega(\xs)\setminus\{0\}$, and set $K_d:=J_d(\xs)\cap J_+(\xs)$. By assumption, $K_d$ is either empty or a singleton.

The gradients $ \{\nabla h_i(\xs)\}_{i\in I} \cup \{\nabla g_j(\xs)\}_{j\in J_=} $ are linearly independent because MFCQ holds for the reduced problem. Suppose that $K_d=\{j_d\}$. We claim that $\nabla g_{j_d}(\xs)$ does not belong to the span of these gradients. Otherwise, every direction orthogonal to the equality gradients of the reduced problem would also be orthogonal to $\nabla g_{j_d}(\xs)$. In particular, this would hold for an MFCQ direction of the reduced problem, contradicting the strict inequality $\nabla g_{j_d}(\xs)^\top z<0$. Hence, $ \{\nabla h_i(\xs)\}_{i\in I} \cup \{\nabla g_j(\xs)\}_{j\in J_=} \cup \{\nabla g_{j_d}(\xs)\} $ is linearly independent.

By Lemma~\ref{connes}, the linearized cones of the original and reduced problems coincide at $\xs$. Thus, $d\in \mathcal{L}_{\Omega'}(\xs)$ and $ \nabla h_i(\xs)^\top d=0$, $i\in I$, $\nabla g_j(\xs)^\top d=0$, $j\in J_=. $

If $K_d=\{j_d\}$, the definition of $J_d(\xs)$ also gives $\nabla g_{j_d}(\xs)^\top d=0$. The implicit function theorem therefore provides a $C^2$ curve $\xi:[0,\varepsilon)\to\mathbb R^n$ such that $\xi(0)=\xs$, $\xi'(0)=d$, and
$$ h_i(\xi(t))=0,\quad i\in I,\qquad g_j(\xi(t))=0,\quad j\in J_=, $$
for every sufficiently small $t\geq0$. If $K_d=\{j_d\}$, the curve can also be chosen so that $g_{j_d}(\xi(t))=0$.

For every $j\in J_+(\xs)\setminus K_d$, we have $\nabla g_j(\xs)^\top d<0$, and hence $ g_j(\xi(t)) = t\nabla g_j(\xs)^\top d+o(t)<0 $ for every sufficiently small $t>0$. The inequalities inactive at $\xs$ remain inactive by continuity. Consequently, $\xi(t)\in\Omega'$ and, by local equivalence, $\xi(t)\in\Omega$ for every sufficiently small $t\geq0$. The local equality property of C-CRSC then gives $ g_j(\xi(t))=0$, $j\in J_-(\xs). $

Because $d\in C_\Omega(\xs)$, we have $\nabla f(\xs)^\top d=0$. Taking the inner product of the KKT stationarity equation with $d$, and using $\nabla h_i(\xs)^\top d=0$ and $\nabla g_j(\xs)^\top d=0$ for every $j\in J_-(\xs)$, yields
$$ 0 = \sum_{j\in J_+(\xs)} \mu_j\nabla g_j(\xs)^\top d. $$
Each term in this sum is nonpositive. Since $\nabla g_j(\xs)^\top d<0$ for every $j\in J_+(\xs)\setminus K_d$, it follows that $\mu_j=0$ for every such $j$. Along $\xi$, all equality constraints vanish, all constraints indexed by $J_-(\xs)\cup K_d$ vanish, and the multipliers associated with $J_+(\xs)\setminus K_d$ are zero. Therefore, $ L(\xi(t),\lambda,\mu)=f(\xi(t)) $ for every sufficiently small $t\geq0$.

Since $\xi$ is feasible, $\xs$ is a local minimizer, and $(f\circ\xi)'(0)=\nabla f(\xs)^\top d=0$, we have $(f\circ\xi)''(0)\geq0$. On the other hand,
\begin{align*}
(f\circ\xi)''(0) &= \left. \frac{d^2}{dt^2} L(\xi(t),\lambda,\mu) \right|_{t=0}\ =d^\top\nabla_{xx}^2L(\xs,\lambda,\mu)d + \nabla_xL(\xs,\lambda,\mu)^\top\xi''(0)\\
&= d^\top\nabla_{xx}^2L(\xs,\lambda,\mu)d,
\end{align*}
where the last equality follows from stationarity. Hence, $ d^\top\nabla_{xx}^2L(\xs,\lambda,\mu)d\geq0.$ Since both $d\in C_\Omega(\xs)\setminus\{0\}$ and $(\lambda,\mu)\in\Lambda(\xs)$ were arbitrary, SSOC holds for every Lagrange multiplier.
\end{proof}
Since MFCQ implies C-CRSC and, under MFCQ, $J_-(\xs)=\emptyset$ and $J_+(\xs)=\mathcal A(\xs)$, Proposition~\ref{prop:ccrsc_single_directional_constraint} immediately yields the following consequence.
\begin{corollary}\label{cor:mfcq_single_directional_constraint}
Let $\xs$ be a local minimizer of \eqref{NLP} satisfying MFCQ. Assume that $ |J_d(\xs)|\leq1$   $\forall d\in C_\Omega(\xs)\setminus\{0\}. $ Then SSOC holds at $\xs$ for every Lagrange multiplier in $\Lambda(\xs)$.
\end{corollary}
Corollary~\ref{cor:mfcq_single_directional_constraint} should be compared with \cite{Baccari2005}, where SSOC is obtained for some Lagrange multiplier under MFCQ, a rank-deficiency-one assumption on the active gradients, and a complementarity-type condition. Corollary~\ref{cor:mfcq_single_directional_constraint} relies instead on a directional assumption on the critical cone and yields SSOC for every Lagrange multiplier.

Under C-CRSC, failure of SSOC for some multiplier therefore requires a nonzero critical direction $d$ with $|J_d(\xs)\cap J_+(\xs)|\geq2$. The following example shows that this threshold is sharp for guaranteeing SSOC for every Lagrange multiplier, even under MFCQ: with two such tangent inequalities, SSOC may fail for some multipliers while holding for others.
\begin{example}[SSOC may fail when $|J_d(x^*)\cap J_+(x^*)|\geq 2$ for some critical direction $d$]\label{ex:ssoc_fails_two_directional}
Consider the problem
$$ \min_{x\in\mathbb R^3}\ f(x):=x_3 \quad\text{s.t.}\quad g_1(x):=x_1^2-x_2^2-x_3\leq0,\quad g_2(x):=x_2^2-x_1^2-x_3\leq0, $$
and $x^*=(0,0,0)$. The gradients at $x^*$ are $\nabla f(x^*)=(0,0,1)$ and $\nabla g_1(x^*)=\nabla g_2(x^*)=(0,0,-1)$. First, $x^*$ is a global minimizer: every feasible point satisfies $x_3\geq x_1^2-x_2^2$ and $x_3\geq x_2^2-x_1^2$, hence $x_3\geq|x_1^2-x_2^2|\geq 0=f(x^*)$.

The linearized cone is $\mathcal{L}_\Omega(x^*)=\{d\in\mathbb R^3:d_3\geq0\}$, and since $-\nabla g_1(x^*)=-\nabla g_2(x^*)=(0,0,1)\notin \mathcal{L}_\Omega(x^*)^\circ$, we have $J_-(x^*)=\emptyset$ and $J_+(x^*)=\{1,2\}$. In particular, MFCQ holds at $x^*$ (the direction $z=(0,0,1)$ satisfies $\nabla g_j(x^*)^\top z<0$), so C-CRSC holds as well. Both inequalities are tangent along every direction with $d_3=0$; hence $J_0(x^*)\cap J_+(x^*)=\{1,2\}$.

The KKT conditions give $\mu_1+\mu_2=1$, $\mu_1,\mu_2\geq0$, so $\Lambda(x^*)=\{(\mu_1,\mu_2):\mu_1+\mu_2=1,\ \mu_1,\mu_2\geq0\}$. The critical cone is $C_\Omega(x^*)=\{(d_1,d_2,0):d_1,d_2\in\mathbb R\}$, and since $\nabla^2 g_1(x^*)=\operatorname{diag}(2,-2,0)$, $\nabla^2 g_2(x^*)=\operatorname{diag}(-2,2,0)$ and $\nabla^2 f(x^*)=0$,
$$ d^\top\nabla^2_{xx}L(x^*,\mu)\,d = 2(\mu_1-\mu_2)(d_1^2-d_2^2),\qquad d\in C_\Omega(x^*). $$

For the multiplier $\mu=(1,0)$ and the critical direction $d=(0,1,0)$, this form equals $-2<0$. Hence SSOC fails at $x^*$ for the multiplier $(1,0)$ (and, symmetrically, for $(0,1)$), even though $x^*$ is a local minimizer satisfying C-CRSC. Since $J_d(x^*)\cap J_+(x^*)=\{1,2\}$ for every critical direction with $d_3=0$, the cardinality assumption of Proposition~\ref{prop:ccrsc_single_directional_constraint} is violated.
\end{example}
MFCQ does not control the rank of gradients tangent to a given direction. C-CRSC provides this control on $\mathcal M$ for the equality gradients and those indexed by $J_-(\xs)$, but not for the additional gradients indexed by $J_d(\xs)\cap J_+(\xs)$.

Restricting rank requirements to critical directions would make the condition objective-dependent. Since $J_d(\xs)\cap J_+(\xs)\subseteq J_0(\xs)\cap J_+(\xs)$ for every nonzero linearized direction $d$, we instead require rank stability on $\mathcal M$ after adjoining any subset of $J_0(\xs)\cap J_+(\xs)$ to the family controlled by C-CRSC. This defines Strong C-CRSC in Section~\ref{sec:strong_c_crsc}.

\section{Multiplier dependence and invariance in second-order analysis}\label{sec:multiplier_invariance}
The preceding section established conditions ensuring WSOC for some multiplier and SSOC for every multiplier. We now examine the dependence of SSOC and the Lagrangian quadratic form on the multiplier, beginning with an example in which only one multiplier satisfies SSOC.
\begin{example}[Example 5.1 \cite{Baccari2004}]
Consider the optimization problem
$$\min\ -x_1 \qquad\text{s.t.}\quad g(x)\leq 0,$$
where $g_1(x)=2x_1^2-x_2^2+2x_3^2+x_1$,  $g_2(x)=-x_2^2+x_1-2x_4$, $g_3(x)=-x_1^2+x_2^2-x_3^2+x_1+x_4$. The point $x^*=(0,0,0,0)$ is a global optimal solution. The gradients of the constraints are given by:
\begin{displaymath}
\nabla g_1(\xs) = (1,0,0,0)^{\top}, \ \nabla g_2(\xs) = (1,0,0,-2)^{\top} \textnormal{ and } \nabla g_3(\xs) = (1,0,0,1)^{\top}.
\end{displaymath}

In addition, the gradient of the objective function is $\nabla f(\xs) = (-1,0,0,0)^{\top}$. From the KKT conditions, we get that $\Lambda(x^*)=\{(\mu_1,\mu_2,\mu_3)\ge 0\mid \mu_1+\mu_2+\mu_3=1, 2\mu_2=\mu_3\}$, and $C_\Omega(x^*)=\{d\in\R^4\mid d_1=d_4=0\}$. Thus,
\begin{align*}
     d^{\top}\nabla^2_{xx}L(x^*,\mu)d=   (-2\mu_1+2\mu_2)d_2^2+(4\mu_1-4\mu_2)d_3^2.
\end{align*}
It follows that the sign of the quadratic form above depends on the choice of the multiplier. In fact, the multiplier $\left(\dfrac{1}{4},\dfrac{1}{4},\dfrac{1}{2}\right)$ is the only one for which the quadratic form is positive semidefinite on $C_\Omega(x^*)$, and hence it is the unique multiplier that satisfies SSOC.
\end{example}
The multiplier-independent validity of SSOC has been studied before through Abadie-type assumptions. In particular, \cite[Theorem~3.1 and Corollary~3.1]{Andreani2017a} show that if the active constraints, viewed as a system of equalities, satisfy Abadie's constraint qualification at $\xs$, then a second-order condition holds for the associated multipliers; in the purely equality-constrained case, this yields SSOC for every Lagrange multiplier. A refinement in the presence of inequalities is given in \cite[Theorem~3.5]{Andreani2017a}, where the relevant subsystem is identified through the index set of positive inequality multipliers $A_\mu^+=\{j\in\mathcal A(\xs):\mu_j>0\}$, and the conclusion holds for all multiplier pairs whose positive set is contained in $A_\mu^+$.

The next proposition identifies the relevant constraints through the linearized cone, independently of the choice of multiplier.
\begin{proposition}
\label{prop:ssoc_every_multiplier_no_directional_gap}
Let $\xs$ be a local minimizer of \eqref{NLP} satisfying Abadie's constraint qualification. Assume that $J_+(\xs)\cap J_0(\xs)=\emptyset$ and that there exists a neighborhood $V$ of $\xs$ such that $g_j(x)=0$ for every $j\in J_-(\xs)$ and $x\in V\cap\Omega$. Then $\Lambda(\xs)\neq\emptyset$, SSOC holds at $\xs$ for every Lagrange multiplier, and
$$ d^\top\nabla_{xx}^2L(\xs,\lambda,\mu)d = d^\top\nabla_{xx}^2L(\xs,\tilde\lambda,\tilde\mu)d $$
for every $d\in C_\Omega(\xs)$ and every $(\lambda,\mu),(\tilde\lambda,\tilde\mu)\in\Lambda(\xs)$.
\end{proposition}
\begin{proof}
If $C_\Omega(x^*)=\{0\}$, SSOC holds trivially; hence, we may assume that $C_\Omega(x^*)\neq\{0\}$. First note that under the assumption $J_+(x^*)\cap J_0(x^*) = \emptyset$, any KKT-multiplier $(\lambda,\mu)\in \R^m\times \R^p_+$ satisfying $0=\nabla f(x^*) +\sum_{i=1}^m \lambda_i \nabla h_i(x^*)+ \sum_{j\in J_-(x^*)} \mu_j\nabla g_j(x^*)+\sum_{j\in J_+(x^*)} \mu_j\nabla g_j(x^*),$ is such that $\mu_{j}=0$ for all $j\in J_+(x^*)$. In fact, the KKT equality implies that for any $d\in C_\Omega(x^*)\setminus\{0\}$, $0 = \sum_{j\in J_+(x^*)} \mu_j\nabla g_j(x^*)^{\top} d.$ Moreover, $J_+(x^*)\cap J_0(x^*) =\emptyset$ implies $\nabla g_j(x^*)^{\top} d<0$ for every $j\in J_+(x^*)$. Hence, the equality can hold only if $\mu_j=0, j\in J_+(x^*)$, independently of the direction $d\in C_\Omega(x^*)$.

Now, consider any $d\in C_\Omega(x^*)\setminus\{0\}$. Since $x^*$ satisfies Abadie's CQ and $d\in \linear$, there is a feasible sequence $\{x^k\}\subset \Omega\setminus\{x^*\}$ converging to $x^*$ such that, for $d^k:=x^k-x^*$, $  d^k/\|d^k\|\to  {d}/{\|d\|}$. Let $(\lambda,\mu)\in\Lambda(x^*)$. Since $\mu_j=0$ for every $j\in J_+(x^*)$, and $g_j(x^k)=0$ for every $j\in J_-(x^*)$ and every sufficiently large $k$, we have $L(x^k,\lambda,\mu)=f(x^k)$. Hence, since $x^*$ is a local minimizer of \eqref{NLP} and $\nabla_x L(x^*,\lambda,\mu)=0$, Taylor's expansion yields
\begin{align*}
0\leq L(x^k,\lambda,\mu)- L(x^*,\lambda,\mu)= \dfrac{1}{2} (d^k)^{\top}\nabla_{xx}^2 L(x^*,\lambda,\mu)d^k+o(\|d^k\|^2)
\end{align*}
with $\dfrac{o(\|d^k\|^2)}{\|d^k\|^2}\to 0$. Dividing  the last equation   by $\|d^k\|^2$, taking the limit as $k\to \infty$,  we conclude that $0\leq d^{\top}\nabla^2_{xx} L(x^*,\lambda,\mu)d.$ Since  $(\lambda,\mu)$ is arbitrary in $\Lambda(\xs)$, the quadratic form is nonnegative for every multiplier.

Finally, for any two multipliers, the difference of their Lagrangians vanishes locally on $\Omega$ and has zero gradient at $\xs$. Applying Taylor's expansion along the same feasible sequence shows that their quadratic forms coincide on $C_\Omega(\xs)$.
\end{proof}
The local equality assumption on the constraints indexed by $J_-(\xs)$ cannot be dropped in Proposition~\ref{prop:ssoc_every_multiplier_no_directional_gap}. Indeed, in Example~\ref{ex:mfcq_reducibility_not_wsoc}, we have $J_+(\xs)=\emptyset$, so that $J_+(\xs)\cap J_0(\xs)=\emptyset$, and Abadie's CQ holds, since $\tangent=\linear=\{d\in\R^2 : d_1=0\}$. However, $g_2(x)=-(x_2-1)^2<0$ at every feasible point $x=(0,x_2)$ with $x_2\neq1$, and SSOC fails for every Lagrange multiplier, since the direction $d=(0,1)$ used in that example belongs to $C_\Omega(\xs)$.

We next establish multiplier invariance under Ref.--McCormick, using an argument adapted from \cite[Theorem~3.1]{Andreani2010b}.
\begin{proposition}
Let $\xs$ be a KKT point of \eqref{NLP} with associated Lagrange multiplier $(\lambda,\mu)$, and suppose that Ref.--McCormick holds at $\xs$. Given $d\in C_\Omega(\xs)$, let $\xi:[0,\varepsilon)\to\Rn$ be a curve associated with $d$ by Definition~\ref{Ref.--McCormick}, and consider $ R(t) := \sum_{i=1}^{m} \lambda_{i} h_{i}(\xi(t)) + \sum_{j \in \mathcal{A}(\xs)} \mu_{j}g_{j}(\xi(t))$. Then $R(t)=0$ for all $t\in[0,\varepsilon)$; in particular, $R'(0)=R''(0)=0$.
\end{proposition}
\begin{proof}
Since $d\in C_\Omega(\xs)$, taking the inner product of the stationarity condition \eqref{kkt} with $d$ gives $\sum_{j\in\mathcal A(\xs)}\mu_j\nabla g_j(\xs)^\top d=0$. As every term in this sum is nonpositive, $\mu_j=0$ whenever $\nabla g_j(\xs)^\top d<0$. On the other hand, by Definition~\ref{Ref.--McCormick}, $h_i(\xi(t))=0$ for every $i$ and $g_j(\xi(t))=0$ for every $j\in\mathcal A(\xs)$ with $\nabla g_j(\xs)^\top d=0$, for all $t\in(0,\varepsilon)$. Hence every term of $R(t)$ vanishes on $(0,\varepsilon)$, and also at $t=0$, since $\xi(0)=\xs$ is feasible and $g_j(\xs)=0$ for $j\in\mathcal A(\xs)$. As $\xi$ is twice differentiable, it follows that $R'(0)=R''(0)=0$.
\end{proof}
The function $R$ plays the role of a measure of complementarity along the curve $\xi$. Differentiating it twice at $t=0$, as in \cite[Equation~(6)]{Andreani2010b}, and using the stationarity condition, we obtain
\begin{equation}\label{r''(0)}
\begin{aligned}
0 = R''(0) &= d^\top\left(\sum_{i=1}^{m}\lambda_i\nabla^2h_i(x^*)+\sum_{j\in\mathcal A(x^*)}\mu_j\nabla^2g_j(x^*)\right)d\\
& \quad +\left(\sum_{i=1}^{m}\lambda_i\nabla h_i(x^*)+\sum_{j\in\mathcal A(x^*)}\mu_j\nabla g_j(x^*)\right)^\top\xi''(0)\\
&=d^\top\left(\sum_{i=1}^{m}\lambda_i\nabla^2h_i(x^*)+\sum_{j\in\mathcal A(x^*)}\mu_j\nabla^2g_j(x^*)\right)d-\nabla f(x^*)^\top\xi''(0).
\end{aligned}
\end{equation}
We now show that Ref.--McCormick guarantees not only SSOC for every multiplier at local minimizers, but also invariance of the Lagrangian quadratic form along critical directions at any KKT point.
\begin{proposition}\label{prop:invariance}
Let $\xs$ be a KKT point of \eqref{NLP} at which the Ref.--McCormick condition holds. Then, for every $d\in C_\Omega(\xs)$, the value of
$$ d^{\top}\left( \nabla^2 f(\xs) + \sum_{i=1}^{m} \lambda_{i}\nabla^{2}h_{i}(\xs) + \sum_{j \in \mathcal {A}(\xs)} \mu_{j}\nabla^{2}g_{j}(\xs)\right)d $$
does not depend on $(\lambda, \mu) \in \Lambda(\xs)$.
\end{proposition}
\begin{proof}
Let $d\in C_\Omega(\xs)$ be a nonzero direction and let $\xi$ be a Ref.--McCormick arc with $\xi(0)=\xs$ and $\xi'(0)=d$. By \eqref{r''(0)} and the stationarity condition,
$$ d^{\top}\Big(\sum_{i=1}^{m}\lambda_i\nabla^2 h_i(\xs) +\sum_{j\in\mathcal A(\xs)}\mu_j\nabla^2 g_j(\xs)\Big)d=\nabla f(\xs)^{\top}\xi''(0) $$
for every $(\lambda,\mu)\in\Lambda(\xs)$. Since the arc $\xi$ depends only on the direction $d$ and not on the multiplier, the right-hand side is the same for all such pairs. Adding $d^{\top}\nabla^2 f(\xs)d$ to both sides yields $ d^{\top}\nabla^2_{xx}L(\xs,\lambda,\mu)d = d^{\top}\nabla^2 f(\xs)d+\nabla f(\xs)^{\top}\xi''(0), $ whose right-hand side is independent of $(\lambda,\mu)$. In particular, for any two multipliers $(\tilde{\lambda},\tilde{\mu}),(\bar{\lambda},\bar{\mu})\in\Lambda(\xs)$,  $ d^{\top}\nabla^{2}_{xx}L(\xs,\tilde{\lambda}, \tilde{\mu})d = d^{\top}\nabla^{2}_{xx}L(\xs,\bar{\lambda}, \bar{\mu})d$, which proves the claim.
\end{proof}
\begin{remark}
The computation in \eqref{r''(0)} was used under CRCQ in \cite{Andreani2010b}. Under Ref.--McCormick, the same curve can be used for every multiplier. Moreover, the identity established in the proof shows that $\nabla f(\xs)^\top\xi''(0)$ is the same for every Ref.--McCormick curve with tangent $d$. Since CRCQ and RCRCQ imply Ref.--McCormick \cite{fazzio2022note}, multiplier invariance also holds under these conditions.
\end{remark}
\begin{figure}
\centering
\resizebox{0.7\textwidth}{!}{%
\begin{tikzpicture}[
    font=\small,
    property/.style={
        rectangle,
        rounded corners=2pt,
        align=center,
        text width=4.8cm,
        minimum height=0.7cm,
        draw=black,
        thick,
        fill=white
    },
    assumption/.style={
        rectangle,
        rounded corners=2pt,
        align=center,
        text width=4.8cm,
        minimum height=1.0cm,
        draw=black!65,
        dashed,
        thick,
        fill=white
    },
    consequence/.style={
        rectangle,
        rounded corners=2pt,
        align=center,
        text width=3.8cm,
        minimum height=0.8cm,
        draw=black,
        double,
        thick,
        fill=white
    },
    arrow/.style={
        -{Stealth[length=2mm]},
        thick,
        draw=black!80
    }
]

\node[property] (RefMcC) at (0,0)
{\textbf{Ref.--McCormick}};

\node[assumption] (NoGap) at (0,-1.6)
{$J_0(\xs)\cap J_+(\xs)=\emptyset$,\\
Abadie's CQ, and\\
$g_j(x)=0$ locally on $\Omega$\\
for every $j\in J_-(\xs)$};

\node[assumption] (Single) at (0,-3.6)
{\textbf{C-CRSC} and\\
$|J_d(\xs)\cap J_+(\xs)|\leq 1$\\
for every $d\in C_\Omega(\xs)\setminus\{0\}$};

\node[assumption] (RankPlusOne) at (0,-5.4)
{\textbf{C-CRSC} and\\
$\operatorname{rank}M(x)
 \leq \operatorname{rank}M(\xs)+1$\\
for every $x$ near $\xs$};

\node[consequence] (SSOCEvery) at (6.2,-1.6)
{\textbf{SSOC for every}\\
\textbf{Lagrange multiplier}};

\node[consequence] (SSOCSome) at (6.2,-3.6)
{\textbf{SSOC for some}\\
\textbf{Lagrange multiplier}};

\node[consequence] (WSOCSome) at (6.2,-5.4)
{\textbf{WSOC for some}\\
\textbf{Lagrange multiplier}};

\draw[arrow] (RefMcC.east) -- (SSOCEvery.north west);
\draw[arrow] (NoGap.east) -- (SSOCEvery.west);
\draw[arrow] (Single.east) -- (SSOCEvery.south west);
\draw[arrow] (RankPlusOne.east) -- (WSOCSome.west);

\draw[arrow] (SSOCEvery.south) -- (SSOCSome.north);
\draw[arrow] (SSOCSome.south) -- (WSOCSome.north);

\end{tikzpicture}%
}

\caption{Sufficient conditions for the second-order necessary conditions considered in this paper. Dashed nodes represent combinations of assumptions, whereas double-bordered nodes represent second-order consequences. Statements involving SSOC and WSOC are understood at a local minimizer.}
\label{fig:second_order_hierarchy}
\end{figure}
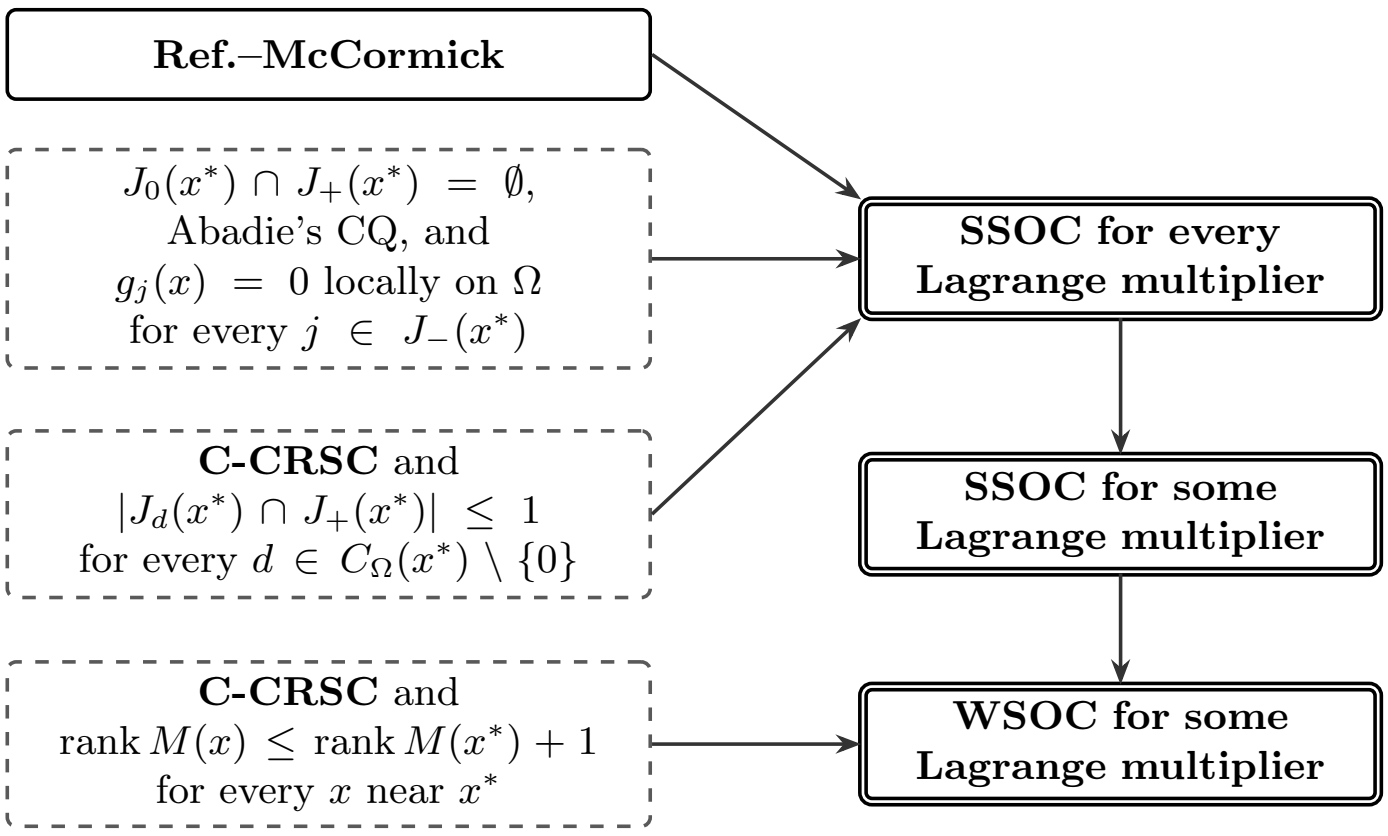

\section{The Strong C-CRSC condition}\label{sec:strong_c_crsc}
C-CRSC supplies the second-order consistency needed to transfer optimality conditions through the MFCQ reduction. Ref.--McCormick further guarantees SSOC for every multiplier and invariance of the Lagrangian quadratic form along critical directions. We now introduce a constant-rank condition implying Ref.--McCormick by extending the rank control of C-CRSC to the additional tangent inequalities indexed by $J_0(\xs)\cap J_+(\xs)$. We then relate this condition to strong-EB and show that it also ensures WSOC for every multiplier at AL-AKKT2 points.
\begin{definition}[Strong C-CRSC] \label{def:strong_c_crsc}
Let $\xs$ be a feasible point of (NLP). We say that the Strong C-CRSC condition holds at $\xs$ if there exist   sets of indexes $\mathcal I\subseteq \{1,\ldots,m\}$ and $\mathcal J\subseteq J_{-}(\xs)$ such that the following conditions hold:
\begin{enumerate}
    \item the rank of $\{\nabla h_\mathcal{I}(x),\nabla g_{\mathcal{J}}(x)\}$ remains constant in a neighborhood of $\xs$;
    \item for each $j\in \mathcal{J}$, there exist multipliers $\lambda_{\mathcal I}\in\R^{|\mathcal I|}$ and $\mu_{\mathcal J}\in \R^{|\mathcal J|}_+$ such that $$-\nabla g_j(\xs)= \nabla h_{\mathcal I}(\xs)\lambda_{\mathcal I}+\nabla g_{\mathcal J}(\xs)\mu_{\mathcal J};$$
    \item there is a neighborhood $V$ of $\xs$ such that for every subset $J\subseteq J_{0}(\xs)\cap J_+(x^*)$   the rank of $\{\nabla h_i(x)\}_{i=1}^{m}\cup\{\nabla g_j(x)\}_{j\in J_{-}(\xs)}\cup\{\nabla g_j(x)\}_{j\in J} $ remains constant for all $x\in V\cap \mathcal{M}$ where $\mathcal{M}= \{h_{\mathcal I}(x)=0, \, g_{\mathcal J}(x)=0\}$.
\end{enumerate}
\end{definition}
Taking $J=\emptyset$ in item~3 shows that Strong C-CRSC implies C-CRSC. The implication is strict: Example~\ref{ex:ssoc_fails_two_directional} satisfies C-CRSC but fails SSOC for some multiplier, whereas Strong C-CRSC guarantees SSOC for every multiplier by Corollary~\ref{cor:strong_c_crsc_ssoc}.

The constraint qualification Strong CRSC was introduced in \cite{andreani2026minimal} in the general setting of nonlinear conic programming, formulated in terms of faces of the underlying cone. This condition relaxes CRCQ by taking into account the structure of the set $J_{-}(x^*)$, while still preserving the strong second-order properties guaranteed by CRCQ. Although the authors explicitly note that the condition is new even in the NLP setting, they do not provide an explicit statement for this case. The following NLP specialization, obtained by identifying faces of the polyhedral cone associated with (NLP) with subsets of the inequality index set, is due to \cite[Definition 4.5.3]{Silveira2023}.
\begin{definition}[cf. Definition 5, \cite{andreani2026minimal}; see also {\cite[Definition 4.5.3]{Silveira2023}}]\label{def:strong_crsc}
Let $\xs$ be a feasible point of \eqref{NLP}. We say that the Strong CRSC condition holds at $\xs$ if there is a neighborhood $V$ of $\xs$ such that, for every subset $J\subseteq J_+(\xs)$, the rank of
$$\{\nabla h_i(x)\}_{i=1}^m\cup\{\nabla g_j(x)\}_{j\in J_-(\xs)}\cup\{\nabla g_j(x)\}_{j\in J}$$
remains constant for all $x\in V$.
\end{definition}

Comparing Definition~\ref{def:strong_c_crsc} with Definition~\ref{def:strong_crsc} highlights how Strong C-CRSC relaxes Strong CRSC along two directions: the rank condition need only be checked over subsets of the directionally active set $J_0(\xs)\cap J_+(\xs)$, rather than the full set $J_+(\xs)$, and only on the reduced manifold $\mathcal M$, rather than on a full neighborhood of $\xs$. The second relaxation is the same one that distinguishes C-CRSC from CRSC. As the next result shows, Strong CRSC indeed implies Strong C-CRSC.
\begin{proposition}
If $\xs$ satisfies Strong CRSC, then $\xs$ satisfies Strong C-CRSC.
\end{proposition}
\begin{proof}
Take $\mathcal I=\{1,\ldots,m\}$ and $\mathcal J=J_-(\xs)$ in Definition~\ref{def:strong_c_crsc} (the trivial, unreduced choice). Item 1 requires the rank of $\{\nabla h_{1,\ldots,m}(x),\nabla g_{J_-(\xs)}(x)\}$ to be constant near $\xs$; this is precisely the $J=\emptyset$ instance of Definition~\ref{def:strong_crsc}. Item 2 holds automatically: since $\mathcal J=J_-(\xs)$, the required representation for each $j\in\mathcal J$ is equivalent to the very definition of $J_-(\xs)$.

For item 3, note that $J_0(\xs)\cap J_+(\xs)\subseteq J_+(\xs)$, so every subset $J'\subseteq J_0(\xs)\cap J_+(\xs)$ appearing in Definition~\ref{def:strong_c_crsc} is, in particular, a subset of $J_+(\xs)$. By Definition~\ref{def:strong_crsc}, the rank of $\{\nabla h_{1,\ldots,m}(x)\}\cup\{\nabla g_{J_-(\xs)}(x)\}\cup\{\nabla g_{J'}(x)\}$ is constant on a full neighborhood $V$ of $\xs$ for every such $J'\subseteq J_+(\xs)$; in particular, it is constant on $V\cap\mathcal M$, where $\mathcal M=\{h_{1,\ldots,m}(x)=0,\,g_{J_-(\xs)}(x)=0\}$. This establishes item 3, and hence Strong C-CRSC holds at $\xs$.
\end{proof}
The converse implication fails, as the next example shows.
\begin{example}[Strong C-CRSC is strictly weaker than Strong CRSC]
\label{ex:strong-ccrsc-vs-strong-crsc}
Consider the constraint system from \cite[Example~4.1]{andreani2025c},
\[ h_1(x)=x_1,\qquad h_2(x)=x_1^2x_2,\qquad g_1(x)=x_1^2-x_3,\qquad g_2(x)=x_3, \]
with $h(x)=0$, $g(x)\leq0$, at $\xs=(0,0,0)$. Its feasible set is the $x_2$-axis, and
\[ \linear=\operatorname{span}\{(0,1,0)\}, \qquad J_-(\xs)=\{1,2\},\qquad J_+(\xs)=\emptyset. \]
Indeed, both inequalities are active at $x^*$ and, since $\linear$ is a subspace, its polar is $\linear^\circ = \{y \in \mathbb{R}^3 : y_2 = 0\}$, which contains both $-\nabla g_1(x^*) = (0,0,1)$ and $-\nabla g_2(x^*) = (0,0,-1)$. The family $\{\nabla h_1(x),\nabla h_2(x), \nabla g_1(x),\nabla g_2(x)\}$ has rank two at $\xs$ and rank three whenever $x_1\neq0$. Thus CRSC, and hence Strong CRSC, fails at $\xs$.

For Strong C-CRSC, take $\mathcal I=\{1\}$ and $\mathcal J=\emptyset$. The gradient $\nabla h_1$ is constant, and on $\mathcal M=\{x:x_1=0\}$ the full family above is constant and has rank two. Since $J_+(\xs)=\emptyset$, these observations verify all requirements of Definition~\ref{def:strong_c_crsc}.
\end{example}
The next example shows that constant rank of the complete family and all singleton subfamilies in item~3 does not suffice to guarantee Ref.--McCormick.
\begin{example}[The need for subsetwise rank control]\label{ex_relaxed}
Consider the constraint system $ g_1(x):=x_1\leq0$,  $g_2(x):=x_1+x_2^2\leq0$, $g_3(x):=-x_2\leq0 $ at $\xs=(0,0)$. The corresponding gradients are
$$ \nabla g_1(x)=(1,0)^\top,\qquad \nabla g_2(x)=(1,2x_2)^\top,\qquad \nabla g_3(x)=(0,-1)^\top. $$

Here, $J_-(\xs)=\emptyset$ and $J_0(\xs)\cap J_+(\xs)=\{1,2,3\}$, since $g_1$ and $g_2$ are tangent to the direction $(0,1)$ and $g_3$ is tangent to $(-1,0)$. Moreover, MFCQ holds at $\xs$ with $z=(-1,1)$, so that C-CRSC holds as well.

Each singleton family has constant rank equal to one in a neighborhood of $\xs$. Moreover, since $\nabla g_1(x)$ and $\nabla g_3(x)$ are linearly independent, the complete family satisfies $ \operatorname{rank} \{\nabla g_1(x),\nabla g_2(x),\nabla g_3(x)\}=2 $ for every $x$ near $\xs$. The pairs indexed by $\{1,3\}$ and $\{2,3\}$ also have constant rank equal to two. However,
$$ \operatorname{rank} \{\nabla g_1(\xs),\nabla g_2(\xs)\}=1\quad \text{whereas}\quad \operatorname{rank} \{\nabla g_1(x),\nabla g_2(x)\}=2 $$
whenever $x_2\neq0$. Hence, only the subfamily indexed by $\{1,2\}$ fails to have constant rank.

For the direction $d=(0,1)\in \linear$, we have $J_d(\xs)=\{1,2\}$. If Ref.--McCormick held, there would exist a curve $\xi$ satisfying

$$ \xi(0)=\xs,\qquad \xi'(0)=d,\qquad\text{and}\qquad g_1(\xi(t))=g_2(\xi(t))=0 $$
for all sufficiently small $t\geq0$. The identity $g_1(\xi(t))=0$ gives $\xi_1(t)=0$, and $g_2(\xi(t))=0$ then gives $\xi_2(t)^2=0$. Thus, $\xi_2(t)=0$, contradicting $\xi'(0)=d$. Therefore, Ref.--McCormick fails at $\xs$.
\end{example}

Example~\ref{ex_relaxed} shows that constant rank of the complete family and its singleton subfamilies does not suffice to guarantee Ref.--McCormick: a proper subfamily associated with a linearized direction may fail to have constant rank. The subsetwise rank requirement in Strong C-CRSC ensures that the constraints tangent to each linearized direction can be incorporated into the equality-type system on $\mathcal M$, allowing us to construct the curves required by Ref.--McCormick.
\begin{theorem}\label{strong-c-crsc}
Let $\xs$ be a feasible point of (NLP). If Strong C-CRSC holds at $\xs$, then Ref.--McCormick also holds at $\xs$.
\end{theorem}
 \begin{proof}
For $d=0$, take $\xi(t)=\xs$. Fix $d\in\linear\setminus\{0\}$ and set $ K:=J_d(\xs)\cap J_+(\xs)$ and $F(x):=\bigl(h(x),g_{J_-(\xs)}(x),g_K(x)\bigr)$. Let $\mathcal I$ and $\mathcal J$ satisfy Definition~\ref{def:strong_c_crsc}, and define $H(x):=\bigl(h_{\mathcal I}(x),g_{\mathcal J}(x)\bigr)$. Then $H$ consists of components of $F$, and item~1 gives constant rank of $DH$ near $\xs$. Since $K\subseteq J_0(\xs)\cap J_+(\xs)$, item~3 gives constant rank of $DF$ on $\mathcal M=\{x:H(x)=0\}$ near $\xs$.

By the definition of $J_d(\xs)$, $DF(\xs)d=0$. Lemma~\ref{lem:level_set_curves} provides a $C^2$ curve $\xi$ such that $ \xi(0)=\xs$, $\xi'(0)=d$, and $F(\xi(t))=F(\xs)=0$. Thus, all equality constraints and all inequalities indexed by $J_-(\xs)\cup K=J_d(\xs)$ hold as equalities along $\xi$. For every $j\in\mathcal A(\xs)\setminus J_d(\xs)$, we have $\nabla g_j(\xs)^\top d<0$, and hence $ g_j(\xi(t)) =t\nabla g_j(\xs)^\top d+o(t)<0 $ for sufficiently small $t>0$. The inactive inequalities remain strict by continuity. Restricting $\xi$ to $[0,\varepsilon)$ therefore gives the curve required by Ref.--McCormick.
\end{proof}
\begin{corollary}\label{cor:strong_c_crsc_ssoc}
Let $\xs$ be a local minimizer of \eqref{NLP}. If Strong C-CRSC holds at $\xs$, then SSOC holds at $\xs$ for every $(\lambda,\mu)\in\Lambda(\xs)$.
\end{corollary}
\begin{proof}
It follows from Theorems~\ref{strong-c-crsc} and~\ref{Ref_imply_ssoc}.
\end{proof}
By Theorem~\ref{strong-c-crsc} and Proposition~\ref{prop:invariance}, at any KKT point satisfying Strong C-CRSC the Lagrangian quadratic form along each critical direction is independent of the multiplier.

\begin{example}[Ref.--McCormick does not imply Strong C-CRSC]\label{ex:refmc-not-strong-ccrsc}
Consider the constraint system $h(x):=x_1=0$, $g_1(x):=-x_3\leq0$,$g_2(x):=x_1-x_3-x_2x_3\leq0$, in $\mathbb R^3$, and $\xs=(0,0,0)$. We have
$$\nabla h(x)=(1,0,0),\quad \nabla g_1(x)=(0,0,-1),\quad \nabla g_2(x)=(1,-x_3,-1-x_2).$$

Both inequalities are active at $\xs$. Since $\nabla h(\xs)=(1,0,0)$, the linearized cone is $\linear=\{d\in\mathbb R^3 : d_1=0,\ d_3\geq0\}$ (both $\nabla g_1(\xs)^\top d=-d_3$ and $\nabla g_2(\xs)^\top d=-d_3$ give the same restriction). Its polar is $\linear^\circ=\{y : y_2=0,\ y_3\leq0\}.$ Since $-\nabla g_1(\xs)=(0,0,1)$ and $-\nabla g_2(\xs)=(-1,0,1)$ both have $y_3=1>0$, neither lies in $\linear^\circ$; hence $J_-(\xs)=\emptyset$ and $g_1,g_2\in J_+(\xs)$. Both are tangent to $d=(0,1,0)\in\linear\setminus\{0\}$, so $J_0(\xs)\cap J_+(\xs)=\{1,2\}$.

Since $J_-(\xs)=\emptyset$, Definition~\ref{def:strong_c_crsc} forces $\mathcal J=\emptyset$, so the only admissible choices are $\mathcal I=\emptyset$, for which $\mathcal M=\mathbb R^3$ (with the usual convention for empty index sets), and $\mathcal I=\{1\}$, for which $\mathcal M=\{x\in\mathbb R^3 : x_1=0\}$. In both cases, $\mathcal M$ contains the plane $\{x : x_1=0\}$. On this plane, the rank of $\{\nabla h(x),\nabla g_1(x),\nabla g_2(x)\}$ equals $2$ whenever $x_3=0$ (for every $x_2$), since $\nabla g_2(x)=(1,0,-1-x_2)$ then lies in $\mathrm{span}\{\nabla h(x),\nabla g_1(x)\}$; but it equals $3$ whenever $x_3\neq0$, since $\nabla g_2(x)$ then acquires a nonzero second component while $\nabla h(x)$ and $\nabla g_1(x)$ do not. As points with $x_3=0$ and $x_3\neq0$ lie arbitrarily close to $\xs$ on this plane, the rank is not constant on $V\cap\mathcal M$ for any neighborhood $V$ of $\xs$, whichever admissible choice is made. Since $\{1,2\}\subseteq J_0(\xs)\cap J_+(\xs)$, item~3 of Definition~\ref{def:strong_c_crsc} fails, and Strong C-CRSC does not hold at $\xs$.

Let $d=(0,d_2,d_3)\in\linear$, $d\neq0$. If $d_3>0$: the curve $\xi(t):=(0,d_2t,d_3t)$ satisfies $h(\xi(t))=0$, $g_1(\xi(t))=-d_3t<0$, and $g_2(\xi(t))=-d_3t-d_2d_3t^2<0$ for all sufficiently small $t>0$.

If $d_3=0$ (so $d_2\neq0$): the curve $\xi(t):=(0,d_2t,0)$ satisfies $h(\xi(t))=g_1(\xi(t))=g_2(\xi(t))=0$ identically, since every term of $g_2$ contains $x_1$ or $x_3$, both identically zero along $\xi$. In both cases $\xi$ is a polynomial (hence $C^2$) curve with $\xi(0)=\xs$, $\xi'(0)=d$, satisfying the requirements of Definition~\ref{Ref.--McCormick}. Hence Ref.--McCormick holds at $\xs$. Therefore, Ref.--McCormick does not imply Strong C-CRSC.
\end{example}

The results established above place Strong C-CRSC between Strong CRSC and the curve-based Ref.--McCormick condition. It strengthens C-CRSC precisely in the directional component relevant to SSOC, while remaining weaker than Strong CRSC and, consequently, than RCRCQ and CRCQ. Note, however, that Strong C-CRSC is not implied by CRSC: in Example~\ref{ex:ssoc_fails_two_directional}, MFCQ, and hence CRSC, holds at $\xs$, whereas SSOC fails for the multiplier $(1,0)$, so that Strong C-CRSC cannot hold there by Corollary~\ref{cor:strong_c_crsc_ssoc}.

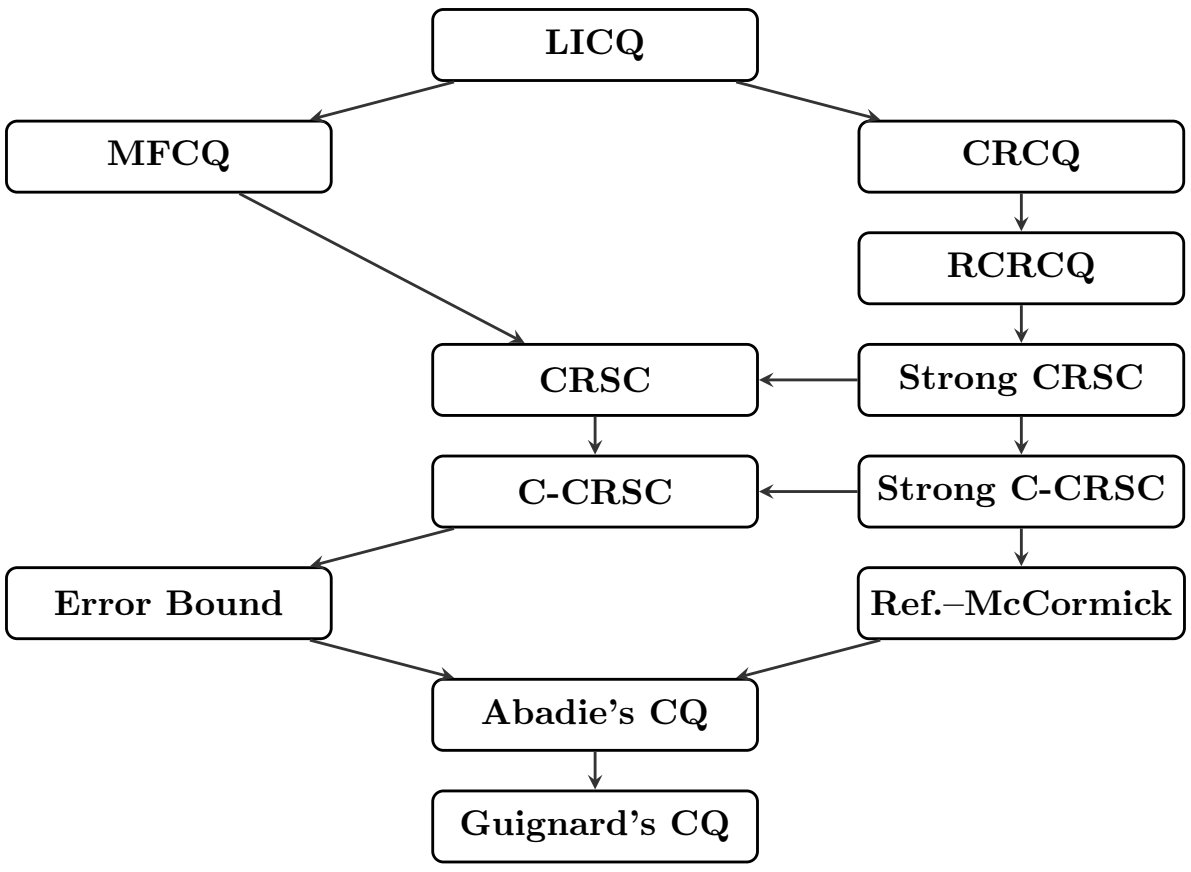
\begin{figure}[H]
\centering
\resizebox{0.6\textwidth}{!}{%

\begin{tikzpicture}[
    classical/.style={rectangle, rounded corners=3pt, text centered, minimum width=3.2cm, minimum height=0.7cm, fill=white!5, draw=black!50!black, thick},
    highlight/.style={rectangle, rounded corners=3pt, text centered, minimum width=3.2cm, minimum height=0.7cm, fill=white!8, draw=black!50!black, thick},
    metric/.style={rectangle, rounded corners=3pt, text centered, minimum width=3.2cm, minimum height=0.7cm, fill=white!8, draw=black!50!black, thick},
    arrow/.style={-stealth, thick, draw=black!80}
]

    \def\xR{4.2}
    \def\xL{-4.2}
    \def\yStep{-1.1}

    \node[classical] (LICQ) at (0, 0) {\textbf{LICQ}};
    \node[classical] (MFCQ) at (\xL, \yStep) {\textbf{MFCQ}};
    \node[classical] (CRCQ) at (\xR, \yStep) {\textbf{CRCQ}};
    \node[classical] (RCRCQ) at (\xR, 2*\yStep) {\textbf{RCRCQ}};
    \node[classical] (CRSC) at (0, 3*\yStep) {\textbf{CRSC}};
    \node[classical] (StrongCRSC) at (\xR, 3*\yStep) {\textbf{Strong CRSC}};
    \node[highlight] (CCRSC) at (0, 4*\yStep) {\textbf{C-CRSC}};
    \node[highlight] (StrongCCRSC) at (\xR, 4*\yStep) {\textbf{Strong C-CRSC}};
    \node[metric] (ErrorBound) at (\xL, 5*\yStep) {\textbf{Error Bound}};
    \node[metric] (RefMcC) at (\xR, 5*\yStep) {\textbf{Ref.--McCormick}};
    \node[classical] (Abadie) at (0, 6*\yStep) {\textbf{Abadie's CQ}};
    \node[classical] (Guignard) at (0, 7*\yStep) {\textbf{Guignard's CQ}};

    \draw[arrow] (LICQ) -- (MFCQ);
    \draw[arrow] (LICQ) -- (CRCQ);
    \draw[arrow] (CRCQ) -- (RCRCQ);
    \draw[arrow] (RCRCQ) -- (StrongCRSC);
    \draw[arrow] (MFCQ) -- (CRSC);
    \draw[arrow] (StrongCRSC) -- (CRSC);
    \draw[arrow] (StrongCRSC) -- (StrongCCRSC);
    \draw[arrow] (CRSC) -- (CCRSC);
    \draw[arrow] (StrongCCRSC) -- (CCRSC);
    \draw[arrow] (CCRSC) -- (ErrorBound);
    \draw[arrow] (StrongCCRSC) -- (RefMcC);
    \draw[arrow] (ErrorBound) -- (Abadie);
    \draw[arrow] (RefMcC) -- (Abadie);
    \draw[arrow] (Abadie) -- (Guignard);

\end{tikzpicture}}
\caption{Implication relations among classical, reduction-based, constant-rank, and curve-based constraint qualifications.}
\label{fig:cq_hierarchy}
\end{figure}

Figure~\ref{fig:cq_hierarchy} summarizes the implication relations among the classical, reduction-based, and curve-based constraint qualifications considered in this paper. Each arrow represents an implication; in particular, the implication from C-CRSC to the error bound property is \cite[Theorem~5.1]{andreani2025c}, and the one from Strong C-CRSC to Ref.--McCormick is Theorem~\ref{strong-c-crsc}. The converse implications fail in general. For the arrows involving Strong C-CRSC, this is shown by Examples~\ref{ex:ssoc_fails_two_directional}, \ref{ex:strong-ccrsc-vs-strong-crsc} and~\ref{ex:refmc-not-strong-ccrsc}; for the remaining arrows, see \cite{Andreani2012a,andreani2025c,andreani2026minimal,Silveira2023} and the references therein.

\subsection{Consequences for second-order augmented Lagrangian methods}

In \cite{Andreani2025ALAKKT2}, the authors introduce AL-AKKT2, a sequential optimality condition satisfied at every feasible accumulation point of a second-order safeguarded augmented Lagrangian method. They prove that strong-EB \cite{Andreani2025ALAKKT2} together with RQN \cite{Andreani2025RQN} ensures WSOC at AL-AKKT2 points, and that Strong CRSC implies both properties. In this section, we show that Strong C-CRSC   ensures WSOC for every Lagrange multiplier at AL-AKKT2 points.

Strong-EB requires a local error bound for $\Omega$ and for each equality system
$$ \Omega_A:=\{x:h(x)=0,\ g_A(x)=0\}, \qquad A_{=0}\subseteq A\subseteq\mathcal A(\xs), $$
where $ A_{=0}:= \{j\in\mathcal A(\xs): g_j=0\text{ on }\Omega\text{ near }\xs\}$. Thus, for each admissible $A$, there are constants $c_A,\delta_A>0$ such that
$$ \operatorname{dist}(x,\Omega_A) \leq c_A\bigl(\|h(x)\|+\|g_A(x)\|\bigr) \quad \text{whenever }\quad\|x-\xs\|<\delta_A. $$

Unlike Strong CRSC, Strong C-CRSC does not imply strong-EB in general.
\begin{example}[Strong C-CRSC does not imply strong-EB]
\label{ex:strong_ccrsc_not_strong_eb}
Consider the inequalities $ g_1(x)=-x_1$, $g_2(x)=-x_2$, $g_3(x)=-x_1-x_2$, and $g_4(x)=-x_1-x_2+x_1^2, $ at $\xs=(0,0)$. The linearized cone is $\mathbb R_+^2$, and $ J_-(\xs)=\emptyset, J_0(\xs)=\{1,2\}$. Indeed, $g_3$ and $g_4$ strictly decrease along every nonzero linearized direction, whereas $g_1$ and $g_2$ are tangent to $e_2$ and $e_1$, respectively. Taking $\mathcal I=\mathcal J=\emptyset$, we have $\mathcal M=\mathbb R^2$. Every subfamily of $\{\nabla g_1,\nabla g_2\}=\{-e_1,-e_2\}$ has constant rank, so Strong C-CRSC holds (MFCQ also holds at $\xs$, since $d=(1,1)$ strictly decreases all active inequalities).

Locally, $\Omega=\mathbb R_+^2$, and no inequality vanishes identically on $\Omega$; hence $A_{=0}=\emptyset$. Strong-EB therefore requires a local error bound for $ \Omega_{\{3,4\}} =\{x:g_3(x)=g_4(x)=0\}=\{0\}$. However, along $x(t)=(t,-t)$, $t>0$, we have
$$ \frac{\operatorname{dist}\bigl(x(t),\Omega_{\{3,4\}}\bigr)} {|g_3(x(t))|+|g_4(x(t))|} =\frac{\sqrt{2}\,t}{t^2} =\frac{\sqrt{2}}{t}\longrightarrow+\infty \qquad\text{as }t\downarrow0. $$
Thus strong-EB fails at $\xs$.
\end{example}

Note that, in the preceding example, the critical subspace is $S_{\Omega}(x^*)=\{0\}$. This is essential to the failure of strong-EB, since the next proposition shows that Strong C-CRSC implies strong-EB whenever the critical subspace is nonzero.
\begin{proposition}\label{prop:strong_ccrsc_strong_eb}
Suppose that Strong C-CRSC holds at $\xs$. If $S_{\Omega}(\xs)\neq\{0\}$, then strong-EB holds at $\xs$.
\end{proposition}

\begin{proof}
For any $0\neq d\in S_{\Omega}(\xs)$, we have $d\in\mathcal L_\Omega(\xs)$ and $J_d(\xs)=\mathcal A(\xs)$. Hence $J_0(\xs)=\mathcal A(\xs)$, and item~3 of Strong C-CRSC applies to every subset of $J_+(\xs)$.

Fix $A_{=0}\subseteq A\subseteq\mathcal A(\xs)$. Since C-CRSC ensures that the constraints indexed by $J_-(\xs)$ are locally equalities on $\Omega$, $ J_-(\xs)\subseteq A_{=0}\subseteq A$. Write $F_A=(h,g_A)$, and let $ H=(h_{\mathcal I},g_{\mathcal J})$, $ \mathcal M=H^{-1}(0)$, where $\mathcal I,\mathcal J$ are the index sets in Strong C-CRSC. All components of $H$ belong to $F_A$. The constant rank of $DH$ makes $\mathcal M$ a smooth manifold near $\xs$. Moreover, $ \operatorname{rank}D(F_A|_{\mathcal M})(x) = \operatorname{rank}DF_A(x)-\operatorname{rank}DH(x). $

By item~3, applied to $A\cap J_+(\xs)$, the right-hand side is constant on $\mathcal M$ near $\xs$. Let $k$ denote the constant rank of $F_A|_{\mathcal M}$. Choose $k$ components of $F_A$ forming a mapping $G_A$ whose restriction to $\mathcal M$ has rank $k$ near $\xs$. These components can be completed to local coordinates $(u,v)$ on $\mathcal M$, with $u=G_A(z)$. The constant-rank theorem ensures that, locally, $F_A(z)=0$ is equivalent to $u=0$.

Writing $z=\psi(u,v)$ in these coordinates, define $\widehat z:=\psi(0,v)\in\Omega_A$. Since $\psi$ is locally Lipschitz, there exists $c_A>0$ such that
$$ \operatorname{dist}(z,\Omega_A) \leq \|z-\widehat z\| \leq c_A\|u\| =c_A\|G_A(z)\| \leq c_A\|F_A(z)\| $$
for all $z\in\mathcal M$ sufficiently close to $\xs$.

Similarly, the constant rank of $DH$ yields a local error bound for $H=0$. Thus, for every $x$ sufficiently close to $\xs$, we can choose $z\in\mathcal M$ such that $ \|x-z\|\leq c\|H(x)\|\leq c\|F_A(x)\|, $ where the last inequality follows because $H$ consists of components of $F_A$. In particular, $z\to\xs$ as $x\to\xs$. Using the error bound on $\mathcal M$ and a local Lipschitz constant $L_A$ for $F_A$, we obtain
$$
\begin{aligned}
\operatorname{dist}(x,\Omega_A)
&\leq \|x-z\|+\operatorname{dist}(z,\Omega_A)
\leq \|x-z\|+c_A\|F_A(z)\|\\
&\leq c_A\|F_A(x)\|
 +(1+c_A L_A)\|x-z\|
\leq \bigl[c_A+c(1+c_A L_A)\bigr]\|F_A(x)\|.
\end{aligned}
$$
Since there are finitely many admissible sets $A$, and C-CRSC also guarantees a local error bound for $\Omega$ \cite{andreani2025c}, strong-EB follows.
\end{proof}
Strong-EB, in turn, does not imply Strong C-CRSC. Together with Example~\ref{ex:strong_ccrsc_not_strong_eb}, the following example establishes their independence.
\begin{example}[Strong-EB does not imply Strong C-CRSC]
Consider, without equality constraints, $ g_1(x)=x_1$, $g_2(x)=x_1e^{x_2}$, and $\xs=(0,0)$. Here $\Omega=\{x:x_1\leq0\}$ and $A_{=0}=\emptyset$. For every nonempty $A\subseteq\{1,2\}$, $\Omega_A=\{x:x_1=0\}$, and the corresponding equality system satisfies a local error bound. Hence Strong-EB holds.

On the other hand, $J_-(\xs)=\emptyset$ and $J_0(\xs)=\{1,2\}$. The only admissible manifold in Strong C-CRSC is $\mathcal M=\mathbb R^2$, and $ \det[\,\nabla g_1(x)\ \nabla g_2(x)\,] =x_1e^{x_2}$. The rank is one at $\xs$ and two whenever $x_1\neq0$. Therefore Strong C-CRSC fails.
\end{example}

Although Strong C-CRSC and strong-EB are independent, Strong C-CRSC still guarantees the passage from AL-AKKT2 to WSOC. We first recall the sequential condition.
\begin{definition}[AL-AKKT2 {\cite{Andreani2025ALAKKT2}}]
\label{def:al_akkt2}
A feasible point $\xs$ satisfies the second-order augmented Lagrangian approximate Karush--Kuhn--Tucker condition (AL-AKKT2) if there exist sequences $x^k\to\xs$, $\rho_k>0$, $\theta_k,\eta_k>0$ with $\theta_k,\eta_k\to0$, and bounded sequences $\bar\lambda^k\in\R^m$ and $\bar\mu^k\in\R_+^p$ such that, setting $ \lambda^k:=\bar\lambda^k+\rho_k h(x^k)$, $\mu^k:=[\bar\mu^k+\rho_k g(x^k)]_+, $ we have $ \|\nabla_x L(x^k,\lambda^k,\mu^k)\|\leq\theta_k, $
\begin{align*}
\nabla_{xx}^2L(x^k,\lambda^k,\mu^k)
+\rho_k\sum_{i=1}^m
\nabla h_i(x^k)\nabla h_i(x^k)^\top +\rho_k
\sum_{j\in \ell}
\nabla g_j(x^k)\nabla g_j(x^k)^\top
\succeq-\theta_k I
\end{align*}
where $\ell=\{j\mid \bar\mu_j^k+\rho_k g_j(x^k)\geq-\eta_k\}$ for every $k$, and $ \min\{-g_j(x^k),\bar\mu_j^k/\rho_k\} \longrightarrow0$ for all $j=1,\ldots,p$.
\end{definition}

We adopt the following equivalent characterization of AL2-regularity \cite[Theorem~5.7]{Andreani2025ALAKKT2}.
\begin{definition}[AL2-regularity]
A feasible point $\xs$ satisfies AL2-regularity if, for every $C^2$ objective function $f$, the validity of AL-AKKT2 at $\xs$ implies WSOC at $\xs$.
\end{definition}
The next theorem shows that Strong C-CRSC ensures this property and, moreover, yields WSOC for every Lagrange multiplier at AL-AKKT2 points. Its proof also uses the implication from the local error bound property to RQN \cite{EB_RQN}.

\begin{theorem}\label{thm:strong_ccrsc_al2}
Strong C-CRSC implies AL2-regularity. Moreover, at a feasible point $\xs$ satisfying Strong C-CRSC, the following statements are equivalent:
\begin{enumerate}
    \item AL-AKKT2 holds;
    \item WSOC holds for some Lagrange multiplier;
    \item $\xs$ is a KKT point and WSOC holds for every Lagrange multiplier.
\end{enumerate}
\end{theorem}
\begin{proof}
Since Strong C-CRSC implies C-CRSC, a local error bound holds at $\xs$ \cite{andreani2025c}. As the constraint functions are $C^2$, this implies RQN \cite{EB_RQN}.

Suppose first that AL-AKKT2 holds. If $S_\Omega(\xs)\neq\{0\}$, Proposition~\ref{prop:strong_ccrsc_strong_eb} ensures strong-EB. Since RQN also holds at $\xs$, \cite[Corollary~4.6]{Andreani2025ALAKKT2} yields WSOC for some Lagrange multiplier.

Now suppose  that $S_\Omega(\xs)=\{0\}$. Let $(x^k,\bar\lambda^k,\bar\mu^k,\rho_k,\theta_k,\eta_k)$ be sequences satisfying Definition~\ref{def:al_akkt2}, and $ \lambda^k:=\bar\lambda^k+\rho_k h(x^k)$, $ \mu^k:=[\bar\mu^k+\rho_k g(x^k)]_+. $ These sequences also satisfy the first-order AL-AKKT condition. Since RQN holds at $\xs$, the first-order boundedness result under RQN \cite{Andreani2025RQN} provides a bounded subsequence of the associated multipliers. Passing to a further subsequence and relabeling, we may assume that $ (\lambda^k,\mu^k)\longrightarrow(\lambda,\mu)$, $\mu\geq0. $

Passing to the limit in the first-order AL-AKKT2 condition, using $x^k\to\xs$, $\theta_k\to0$, and $(\lambda^k,\mu^k)\to(\lambda,\mu)$, yields stationarity. Moreover, the complementarity requirement $ \min\{-g_j(x^k),\bar\mu_j^k/\rho_k\}\longrightarrow0 $ ensures that $\mu_j=0$ whenever $g_j(\xs)<0$. Since $\xs$ is feasible and $\mu\geq0$, we conclude that $(\lambda,\mu)\in\Lambda(\xs)$. Finally, for every $(\widetilde\lambda,\widetilde\mu)\in\Lambda(\xs)$, $ d^\top\nabla_{xx}^2 L(\xs,\widetilde\lambda,\widetilde\mu)d=0$ for all $d\in S_\Omega(\xs)=\{0\}. $ Therefore, WSOC holds for every Lagrange multiplier.

We next prove that statement~2 implies statement~3. Suppose that WSOC holds for some $(\lambda,\mu)\in\Lambda(\xs)$. Since Strong C-CRSC implies Ref.--McCormick, Proposition~\ref{prop:invariance} ensures that the Lagrangian quadratic form is independent of the multiplier on $C_\Omega(\xs)$. As $S_\Omega(\xs)\subseteq C_\Omega(\xs)$, WSOC holds for every Lagrange multiplier. Thus, statement~3 holds.

It remains to prove that statement~3 implies statement~1. Suppose that $\xs$ is a KKT point and that WSOC holds for every Lagrange multiplier. Choose any $(\lambda,\mu)\in\Lambda(\xs)$, and set $ Q:=\nabla_{xx}^2L(\xs,\lambda,\mu)$ and $ B:=[\,\nabla h(\xs)\ \nabla g_{\mathcal A(\xs)}(\xs)\,]. $ Since $S_\Omega(\xs)=\ker B^\top$, the matrix $Q$ is positive semidefinite on $\ker B^\top$.

We claim that, for every $\varepsilon>0$, there exists $\rho_\varepsilon>0$ such that $ Q+\rho BB^\top\succeq-\varepsilon I$ for all $\rho\geq\rho_\varepsilon. $ Otherwise, there would exist $\varepsilon>0$, $\rho_\ell\to\infty$, and unit vectors $d^\ell$ satisfying $ (d^\ell)^\top Qd^\ell +\rho_\ell\|B^\top d^\ell\|^2<-\varepsilon. $ Passing to a subsequence, assume that $d^\ell\to d$, with $\|d\|=1$. Since $(d^\ell)^\top Qd^\ell\geq-\|Q\|$, we obtain $B^\top d^\ell\to0$, hence $B^\top d=0$. Moreover, the nonnegativity of the penalty term gives $ d^\top Qd =\lim_{\ell\to\infty}(d^\ell)^\top Qd^\ell \leq-\varepsilon$, contradicting WSOC.

Take $x^k=\xs$, $\bar\lambda^k=\lambda$, $\bar\mu^k=\mu$, and $\theta_k=\eta_k=1/k$. The constant primal sequence is admissible because Definition~\ref{def:al_akkt2} only requires $x^k\to\xs$. Choose $\rho_k\geq k$ sufficiently large that $ Q+\rho_kBB^\top\succeq-\theta_kI$ and $\rho_k g_j(\xs)<-\eta_k$ $\forall j\notin\mathcal A(\xs). $ By feasibility and complementarity, $ \bar\lambda^k+\rho_k h(x^k)=\lambda$ and $[\bar\mu^k+\rho_k g(x^k)]_+=\mu. $ Thus, the augmented Lagrangian gradient equals $\nabla_xL(\xs,\lambda,\mu)=0$. Furthermore, the index set in the second-order AL-AKKT2 condition is exactly $\mathcal A(\xs)$, so the corresponding matrix is $Q+\rho_kBB^\top$. Finally, $ \min\{-g_j(x^k), {\bar\mu_j^k}/{\rho_k}\}=0$ for all $j,k. $ The multiplier estimates are constant and therefore bounded. Hence, all requirements of Definition~\ref{def:al_akkt2} hold, proving statement~1. This establishes the equivalence of statements~1, 2, and~3.

Finally, since the implication $1\Rightarrow2$ holds for every $C^2$ objective function, $\xs$ satisfies AL2-regularity by definition.
\end{proof}
\begin{corollary}
Let $\xs$ be a feasible accumulation point of the second-order safeguarded augmented Lagrangian method considered in \cite{Andreani2025ALAKKT2}. If Strong C-CRSC holds at $\xs$, then $\xs$ is a KKT point and WSOC holds for every Lagrange multiplier.
\end{corollary}
\begin{proof}
Every feasible limit point of the method satisfies AL-AKKT2. Apply Theorem~\ref{thm:strong_ccrsc_al2}.
\end{proof}

This extends the convergence guarantee under Strong CRSC to the strictly weaker Strong C-CRSC and establishes WSOC for every multiplier at feasible accumulation points. Together with the preceding results, Strong C-CRSC therefore guarantees multiplier-independent second-order conditions in both settings: SSOC at local minimizers and WSOC at AL-AKKT2 points.

\section{Conclusions}
\label{sec:conclusions}
Under C-CRSC, the MFCQ reduction preserves the Lagrangian quadratic forms on the linearized cone, so SSOC transfers in both directions. At a local minimizer, the rank-plus-one assumption also yields WSOC for some multiplier. An example shows that MFCQ-reducibility alone is insufficient even to transfer WSOC. Under C-CRSC, at most one active inequality outside $J_-(\xs)$ tangent to each nonzero critical direction suffices for SSOC for every multiplier at a local minimizer. Strong C-CRSC is strictly weaker than Strong CRSC and implies Ref.--McCormick, which yields SSOC for every multiplier at local minimizers and multiplier invariance of the Lagrangian quadratic form along critical directions at KKT points.

The sequential analysis also connects Strong C-CRSC with second-order augmented Lagrangian methods. Although Strong C-CRSC and strong-EB are independent, Strong C-CRSC implies strong-EB whenever the critical subspace is nonzero. This yields AL2-regularity and WSOC for every multiplier at feasible accumulation points of the method considered in \cite{Andreani2025ALAKKT2}, extending the guarantee previously established under Strong CRSC.

Future work concerns sequential conditions capable of ensuring SSOC at algorithmic accumulation points, rather than only WSOC. The multiplier invariance established here also motivates investigating second-order stationarity criteria that are independent of the multiplier estimates along algorithmic sequences.

\section*{Acknowledgments}
Generative AI tools were used during the preparation of this manuscript to improve the exposition, to condense the text, and to assist in checking proofs, examples, and bibliographic entries. All statements, proofs, and examples were verified by the authors, and all cited works were read by the authors. The authors assume responsibility for all content.

\bibliographystyle{siamplain}
\bibliography{refs_SecondOrder}

\end{document}